\documentclass[lettersize,journal]{IEEEtran}
\usepackage{cite}
\usepackage{amsmath,amssymb,amsfonts}
\usepackage{algorithm}
\usepackage{algcompatible}
\usepackage{graphicx}
\usepackage{textcomp}
\usepackage{float}
\usepackage{multicol}
\usepackage{arydshln}
\usepackage{amsmath}
\usepackage{amsthm}
\usepackage{amssymb}
\usepackage{amsfonts}
\usepackage{graphicx}
\usepackage{mathrsfs}
\usepackage{subfigure}
\usepackage{url}
\usepackage{booktabs}
\usepackage{float}
\usepackage{color}
\usepackage{bm}
\usepackage{graphicx}
\usepackage{epstopdf}
\usepackage{algpseudocode}
\usepackage{arydshln}

\newcommand{\col}{\hbox{col}}
\newtheorem{assmp}{\bf Assumption}

\newtheorem{pro}{\bf Problem}

\newtheorem{rem}{\bf Remark}

\newtheorem{lem}{\bf Lemma}

\newtheorem{thm}{\bf Theorem}

\newtheorem{defin}{\bf Definition}

\newenvironment{Prf}{\noindent{\emph{Proof:}}}{\hfill $\Box$\par}

\newcommand{\EQ}{\begin{eqnarray}}
\newcommand{\EN}{\end{eqnarray}}
\newcommand{\EQQ}{\begin{eqnarray*}}
\newcommand{\ENN}{\end{eqnarray*}}

\ifCLASSINFOpdf
\else
\fi

\begin{document}
\title{Data-Driven Output-Based Cooperative Output Regulation for Unknown Linear Systems}

\author{Haoyan~Lin~and~Jie~Huang,~\IEEEmembership{Life Fellow,~IEEE}
\thanks{This work was supported by the Research Grants Council of the Hong Kong Special Administration Region under grant No. 14202425.}
\thanks{The authors are with the Department of Mechanical and Automation Engineering, The Chinese University of Hong Kong, Hong Kong (e-mail: hylin@mae.cuhk.edu.hk; jhuang@mae.cuhk.edu.hk. Corresponding author: Jie Huang.)}}

\maketitle

\begin{abstract}
The state feedback cooperative output regulation problem for unknown linear systems has been studied using both policy iteration (PI) and value iteration (VI) based data-driven approaches. In this paper, by utilizing a distributed internal model, we further address the cooperative output regulation problem for unknown linear systems via output feedback control laws, using both PI- and VI-based data-driven approaches.
We first derive an auxiliary system for each follower based on a state observer, without explicitly relying on the observer gain. A salient feature of this auxiliary system is that its input matrix is known.
We then show that the output-based cooperative output regulation problem for the original plant can be converted into the state-based cooperative output regulation problem for the auxiliary system.
Finally, we implement the proposed output feedback control law using both PI- and VI-based data-driven approaches, making it applicable to unknown linear systems.
In the special case where there is no disturbance, by taking advantage of the known input matrix of the auxiliary system, our result significantly weakens the solvability conditions and reduces the computational cost compared with the existing cooperative output synchronization results, which only address the asymptotic tracking problem.

\end{abstract}


\IEEEpeerreviewmaketitle

\section{Introduction}
The cooperative output regulation problem (CORP) aims to design a distributed control law for the multi-agent systems such that the output of each subsystem tracks a class of reference inputs while rejecting disturbances. This problem generalizes the output regulation problem from single-agent systems to multi-agent systems. There are two approaches to dealing with the output regulation problem (ORP): the feedforward control approach and the internal model approach \cite{Davison1976, Francis1976, Francis1977, Huang2004}. The extension of these two approaches  to multi-agent systems gives rise to the distributed observer approach \cite{Su2012, Cai2022} and the distributed internal model approach \cite{Su2012general, Cai2022}, respectively. Recently, extensive efforts have been made to handle  the ORP and CORP for unknown linear systems by integrating the adaptive dynamic programming (ADP) technique with the aforementioned approaches.  

The adaptive dynamic programming technique is a powerful tool to address the optimal control problem without requiring prior knowledge of the system dynamics \cite{Lewis2012, Meyn2022, sutton2018reinforcement}. 
 \cite{Vrabie2009} first studied the linear quadratic regulator (LQR) problem for
linear systems with the system matrix unknown by the {\color{black}PI method.} Subsequently, \cite{Jiang2012} extended this approach to tackle the LQR problem when both the system matrix and input matrix are unknown. However, \cite{Vrabie2009} and \cite{Jiang2012} rely on an initial stabilizing feedback gain to start the iteration process.
To overcome this limitation, \cite{Bian2016} studied the same problem as \cite{Jiang2012} using the {\color{black}VI method}, which does not require an initial stabilizing feedback gain.   {\color{black}References \cite{Vrabie2009, Jiang2012, Bian2016}} only considered the state feedback control law. 
Since the full state of a system is usually unavailable, output feedback control law is more practical.  \cite{Rizvi2019} and \cite{LinLQR} addressed the LQR problem using output feedback control laws. In particular, \cite{Rizvi2019} proposed a state observer that does not explicitly rely on the system matrix and output matrix of the unknown system. \cite{LinLQR} further introduced an auxiliary system based on \cite{Rizvi2019} and showed that the state-based LQR solution for the auxiliary  system will lead to the output-based LQR solution for the original system.

Based on the approaches mentioned above, \cite{Gao2016} and \cite{Jiang2022} further considered the output regulation problem by integrating the PI and VI methods with the feedforward control approach. 
The VI approach was then adapted in \cite{Lin2025} to solve the output regulation problem by the internal model approach. More recently, \cite{LinLORP} combined the method proposed in \cite{LinLQR} with the internal model approach to solve the output regulation problem using an output feedback control law.
To extend the output regulation problem to multi-agent systems, \cite{Gao2017} solved the cooperative output regulation problem by integrating the distributed observer approach \cite{Su2012} with the PI approach. However, \cite{Gao2017} relied on the distributed observer approach which needs to solve the regulator equation. Subsequently, \cite{LinCORPac} addressed the cooperative output regulation problem by integrating the distributed internal model approach and the distributed observer approach. More recently, \cite{LinCORP} further improved the results of \cite{LinCORPac} by 
avoiding the use of the distributed observer. Therefore, the approach in \cite{LinCORP} has significantly reduced the computational cost and does not require waiting for observer convergence.  Nevertheless, since the full-state measurements are usually unavailable,   \cite{Chen2023} further considered a special case of the cooperative output regulation problem where there is no disturbance using an output feedback control law.

In this paper, we further consider the cooperative output regulation problem for the general case by output feedback control utilizing the distributed internal model. The main features of this paper are summarized as follows:
\begin{itemize}
\item[1)]  One of the major challenges in dealing with the disturbances is that the  state observer does not converge to the state of the original system in the presence of the disturbance. We overcome this difficulty by establishing a relation between the state of the original system and that of the state observer, laying a foundation for compensating the disturbances.

\item[2)] We introduce an auxiliary multi-agent system and show that the data-driven output-based cooperative output regulation problem for the given multi-agent system can be converted into the data-driven state-based cooperative output regulation problem for the auxiliary multi-agent system. 

\item[3)] By taking advantage of the fact that the input matrix of the auxiliary multi-agent system is known, we have significantly reduced 
the number of unknown variables resulting from both PI and VI algorithms, thereby significantly  reducing the computation cost and weakening the solvability conditions for our approaches.

\item[4)]  Even in the special case where there is no disturbance, our approach still significantly {\color{black}improves upon the approach in \cite{Chen2023}} in terms of the solvability conditions and the computational cost. This point will be compared in detail in Remark \ref{remnod}.

\end{itemize}

The rest of the paper is organized as follows. Section \ref{Preliminaries} summarizes the state-based and output-based approaches for the output regulation problem. In Section \ref{modelBased}, we introduce  an  auxiliary multi-agent system and show that the output-based cooperative output regulation problem for the given multi-agent system can be converted into the  state-based cooperative output regulation problem for the auxiliary multi-agent system. 
In 	Section \ref{modelFree}, we further show that the state-based cooperative output regulation problem for the auxiliary multi-agent system can be solved  by both PI and VI approaches, leading to the solution of the  
 model-free output-based  cooperative output regulation problem for the given multi-agent system.
 In section \ref{eg}, we use {\color{black}the simulation examples} to illustrate the effectiveness of the proposed method. Section \ref{conclusion} concludes the paper. 

\indent\textbf{Notation}
Throughout this paper, $\mathbb{R}$, $\mathbb{N}$, $\mathcal{P}^n$ represent the sets of real numbers, nonnegative integers, and all $n\times n$ real, symmetric and positive semidefinite matrices, respectively.
$||\cdot||$ represents the Euclidean norm for vectors and the induced norm for matrices.
$\mbox{col} (x_1,\cdots,x_N )=[x_1^T,\cdots,x_N^T]^T  \in \mathbb{R}^{Nn}$ with $x_i \in \mathbb{R}^n, i=1,\cdots,N$.
$\otimes$ is the notation of the Kronecker product.
$I_{N}$ represents an $N \times N$ identity matrix.
For any matrix $A \in \mathbb{R}^{n \times m}$,
$\text{vec}(A)=\mbox{col} (A^1, A^2, \cdots, A^m)\in \mathbb{R}^{nm}$, where for $i=1,\cdots,m$, $A^i \in \mathbb{R}^n$ is the $i$th column of $A$. 
For vector $b=[b_1,b_2,\cdots,b_n]^T\in \mathbb{R}^n$, we define $\text{vecv}(b)=[b_1^2, b_1b_2, \cdots,b_1b_n,b_2^2,b_2b_3,\cdots,b_{n-1}b_n,b_n^2]^T \in \mathbb{R}^{\frac{n(n+1)}{2}}$.
For a symmetric matrix $P=[p_{ij}]_{n\times n}\in \mathbb{R}^{n\times n}$, we define $\text{vecs}(P)=[p_{11},2p_{12}, \cdots, 2p_{1n},p_{22}, 2p_{23},\cdots,2p_{n-1,n},p_{nn}]^T \in \mathbb{R}^{\frac{n(n+1)}{2}}$.
For a column vector $v\in \mathbb{R}^n$, $|v|_P=v^TPv$.
$\mbox{diag}(a_1,...,a_n)$ represents the diagonal matrix $\left[\begin{array}{ccc}
a_1&&\\
&\ddots&\\
&&a_n
\end{array}\right]$.
For $A\in \mathbb{R}^{n\times n}$, $\sigma(A)$ denotes the spectrum of $A$.
'$\mbox{block~diag}$' denotes the block diagonal matrix operator.
For a positive semidefinite matrix $Q\in \mathcal{P}^n$, $\sqrt{Q}$ denotes the positive semidefinite square root.

\section{Preliminaries and Problem Formulation}\label{Preliminaries}
\indent In this section, we summarize the results on state-based and output-based approach to linear output regulation problem based on \cite{Huang2004} and \cite{LinLORP}, respectively. 

Consider the continuous-time linear systems in the following form:
\begin{equation}\label{lisys2}
\begin{aligned} 
\dot{x}=&Ax+Bu+Ev\\
y=&Cx\\
e=&Cx+Fv
\end{aligned}
\end{equation}
where $x\in \mathbb{R}^n$ is the system state, $u\in\mathbb{R}^m$ is the input, $y\in \mathbb{R}^p$ and $e\in \mathbb{R}^p$ are the measurement output and regulated output, respectively. $v\in \mathbb{R}^q$ is the state of the exosystem as follows:
\begin{align}\label{leader}
\dot{v}=Sv
\end{align}

The output regulation problem is defined as follows:
\begin{pro}\label{LORP}
Given  plant \eqref{lisys2} and exosystem \eqref{leader}, design a feedback control law $u$ such that the closed-loop system is exponentially stable with $v$ set to zero and $\lim_{t \to \infty} e(t)=0$. 
\end{pro}

Some standard assumptions needed for solving the output regulation problem are listed as follows.
\begin{assmp}\label{ass1}
The pair $(A,B)$ is stabilizable.
\end{assmp}
	
\begin{assmp}\label{ass4}
	The pair $(A,C)$ is observable.
\end{assmp}

\begin{assmp}\label{ass2}
All the eigenvalues of $S$ have nonnegative real parts.
\end{assmp}
	
\begin{assmp}\label{ass3}
For all $\lambda \in \sigma(S)$, $\textup{rank}\left(\begin{bmatrix}
A-\lambda I_n & B\\
C & \bf{0}
\end{bmatrix}\right)=n+p$.
\end{assmp}

\begin{assmp} \label{ass5}
	The minimal polynomial of $S$ is known.
\end{assmp}

 \begin{rem}
 As explained in Remark 1.3 of \cite{Huang2004}, Assumptions \ref{ass1} and \ref{ass3} are necessary, and Assumption \ref{ass2} is made for convenience and is not necessary.  Assumption \ref{ass4} is slightly stronger than the one that the pair $(A,C)$ is detectable.   Assumption \ref{ass5} is made since the internal model to be introduced below is part of the control law.
  \end{rem}

In order to make use of the internal model principle, we present the concept of minimal $p-copy$ internal model of the  matrix $S$ as follows.
\begin{defin} \color{black}
	A pair of matrices $(G_1,G_2)$ is said to incorporate the minimal $p-\textup{copy}$ internal model of the matrix $S$ if
	\begin{align}\label{internalmodel}
		G_1=\mbox{block~diag}\underbrace{[\beta,\cdots,\beta]}_{p-tuple}, \; G_2=\mbox{block~diag}\underbrace{[\sigma,\cdots,\sigma]}_{p-tuple}
	\end{align}
	where $\beta$ is a constant square matrix whose characteristic polynomial equals the minimal polynomial of $S$, and $\sigma$ is a constant column vector such that $(\beta, \sigma)$ is controllable.
\end{defin}

The internal model for  exosystem \eqref{leader} is defined as follows.
\begin{align} \label{z}
	\dot{z}=G_1z+G_2e
\end{align}
where $z \in \mathbb{R}^{n_z}$.

Based on Lemmas 1.26 and  1.27 of \cite{Huang2004}, 
the role of the internal model is summarized as follows:
\begin{lem} \label{lem1x}
	Under Assumptions \ref{ass1}-\ref{ass3}, let $(G_1,G_2)$ be the minimal \textit{p}-copy internal model of $S$. Then, \\
	(i) The pair  $\begin{bmatrix}
		A & \bf{0}\\
		G_2C & G_1
	\end{bmatrix}$ and $\begin{bmatrix}
		B\\
		\bf{0}
	\end{bmatrix}$ is stabilizable. \\
	(ii) For any $V \in \mathbb{R}^{p \times q}$, if the following matrix equation  \\
	\begin{equation}\label{sylv2}
		Z S = G_1 Z + G_2 V
	\end{equation}
	has a solution  $Z \in \mathbb{R}^{n_z \times q}$, then $V = \mathbf{0}$.
	
\end{lem}

Let $\xi=\col (x,z)$.  Combining \eqref{lisys2} with \eqref{z} gives the following so-called augmented system:
\begin{subequations}\label{aug}
	\begin{align}
		\dot{\xi} &=\begin{bmatrix}
			A & \bf{0}\\
			G_2C & G_1
		\end{bmatrix}\xi+
		\begin{bmatrix}
			B\\
			\bf{0}
		\end{bmatrix}u+
		\begin{bmatrix}
			E\\
			G_2F
		\end{bmatrix}v\\
		e&=\begin{bmatrix}
			C & \bf{0}
		\end{bmatrix}\xi+Fv
	\end{align}
\end{subequations}
Let $Y=\begin{bmatrix}
	A& \bf{0}\\ {G}_2C&{G}_1
\end{bmatrix}$,  $J=\begin{bmatrix}
		B\\ \bf{0}
	\end{bmatrix}$, and $\bar{E} = \begin{bmatrix}
	E\\G_2F
\end{bmatrix}$. Then \eqref{aug} can be put into the following compact form:
\begin{align}\label{augcom}
	\dot{\xi}=&Y\xi+Ju+ \bar{E}v
\end{align}

Then, based on Lemma 1.26 and Remark 1.28 of \cite{Huang2004}, the solvability of Problem \ref{LORP} is summarized by the following theorem.

\begin{thm} \label{thm1}
	Under Assumptions \ref{ass1}-\ref{ass3}, let $(G_1,G_2)$ be the minimal \textit{p}-copy internal model of $S$.  Let  $K=\begin{bmatrix}
		K_x & K_z
	\end{bmatrix}$ be such that $Y+ JK$ is Hurwitz. Then Problem \ref{LORP} is solved by the following dynamic state-feedback control law
	\begin{subequations} \label{uz}
		\begin{align}
			u=&K_xx+K_zz \label{u}\\
			\dot{z}=&G_1z+G_2e 
		\end{align}
	\end{subequations}
	Moreover, let $L$ be such that $A- LC$ is Hurwitz.  Then Problem \ref{LORP} is solved by the following dynamic output-feedback control law
	\begin{subequations} \label{uzo}
		\begin{align}
			u &=K_x \hat{x}+K_zz \\
			\dot{\hat{x}} & = A \hat{x} + B u + L (y - C \hat{x}) \label{uzob} \\
			\dot{z}& =G_1z+G_2e
		\end{align}
	\end{subequations}
\end{thm}

The compensator \eqref{uzob} is called Luenburger observer. 
As pointed out in \cite{LinLORP},
since the  output-feedback control law \eqref{uzo} is defined by unknown matrices $A$, $B$, $C$, and $L$, it  cannot be implemented without knowing these matrices. In what follows, we will summarize an alternative output feedback control law developed in \cite{LinLORP}. In conjunction with the VI- or PI-based learning approach, this control law will lead to a model-free approach to solving the output regulation problem by an output-feedback control law.

Let us first introduce a state observer that does not explicitly rely on the observer gain \cite{Rizvi2019}.
Let $\Lambda(s)=\textup{det}(sI-A+LC) = s^n + \alpha_{n-1} s^{n-1} + \cdots+ \alpha_1 s + \alpha_0$, where $A-LC$ is Hurwitz. Then $(sI-A+LC)^{-1}=\frac{D_{n-1}s^{n-1}+D_{n-2}s^{n-2}+\cdots+D_1s+D_0}{\Lambda(s) }$ where $D_i\in \mathbb{R}^{n\times n}, i=0,1,\cdots, n-1$.
Let $\zeta^i(t)\in \mathbb{R}^n$ be governed by the following system:
\begin{align} 
	\dot{\zeta}^i (t)=\mathcal{A} \zeta^i (t) +b w_i(t), ~~i = 1, \cdots, m+p
\end{align}
where $w_i (t) = u_i (t)$, $i = 1, \cdots, m$,  $w_i (t) = y_{i-m}(t)$, $i = m+1, \cdots, m+p$, and
 \begin{align*}
	\mathcal{A}=\begin{bmatrix}
		0&1&0& \cdots& 0\\
		0& 0& 1& \cdots & 0\\
		\vdots & \vdots&\vdots& \vdots& \vdots\\
		0 & 0& 0& \cdots& 1\\
		-\alpha_0 & -\alpha_1& -\alpha_2& \cdots& -\alpha_{n-1}
	\end{bmatrix},~ b=\begin{bmatrix}
		0\\0\\ \vdots \\0\\ 1
	\end{bmatrix}
\end{align*}

Let $\zeta = \col (\zeta^1, \cdots,  \zeta^{p+m} )$ and  $M = [M_1,\cdots ,M_{p+m}]$ where $M_i =  [D_0 f_i ,\cdots ,D_{n-1} f_i]$ with $f_i$ the $i^{th}$ column of $B$ for $i =1, \cdots, m$ and $(i - m)^{th}$ column of $L$ for $i = m+1, \cdots, m+p$.

By definition, the dynamics of $\zeta$ is governed by the following compensator:
\begin{align}\label{dyz}
	\dot{\zeta}= (I_{m+p}\otimes \mathcal{A}) \zeta+ B_\zeta u+E_\zeta y
\end{align}
where $B_\zeta = \begin{bmatrix}
	I_m\otimes b\\ {\bf0}
\end{bmatrix} $  and $E_\zeta=\begin{bmatrix}
	{\bf0}\\I_p\otimes b
\end{bmatrix}$.

\begin{rem}
	Since $\Lambda(s)$ is user-defined, $\mathcal{A}$ and $b$ are known and hence \eqref{dyz} is also known. 
	It was shown in \cite{Rizvi2019} that, when $v$ is set to zero, $M\zeta$ will converge to $x(t)$ asymptotically. Thus, \eqref{dyz} can be viewed as a model-free observer for \eqref{lisys2} when $v=0$.
However, {\color{black}in the presence of $v$},  $M\zeta$ will not converge to $x(t)$. Instead,  as shown in \cite{LinLORP},
$x(t)$ would converge to $M\zeta+Xv$ exponentially, where $X \in \mathbb{R}^{n \times q}$ is the unique solution to the following Sylvester equation:
\begin{align}
	XS=(A-LC)X+E
	\end{align}
\end{rem}

Let $e_x=M\zeta+Xv-x$. Then $e_x(t)$ is governed by the following dynamic system
\begin{align}
 \dot{e}_x(t)=(A-LC) e_x(t)
\end{align}

Then, substituting $y=Cx=C(M\zeta+Xv-e_x(t))$ into \eqref{dyz} gives
\begin{align}\label{dyz2}
	\dot{\zeta}= A_\zeta \zeta+ B_\zeta u+ E_\zeta CXv- E_\zeta C e_x
\end{align}
where $ A_\zeta=I_{m+p}\otimes \mathcal{A}+E_\zeta CM$.

Also, substituting $e=Cx+Fv=C(M\zeta+Xv-e_x(t))+Fv$ into \eqref{z} gives
\begin{align}\label{z2}
	\dot{z}= G_2 CM \zeta+ G_1 z+ G_2(CX+F)v- G_2 C e_x
\end{align}

Let $\rho=\mbox{col} (\zeta, z) \in \mathbb{R}^{n_\rho}$ with $n_{\rho}=n(m+p)+n_z$. When $t\geq t_0$ for some sufficient large $t_0>0$, the effect of $e_x$ can be neglected and the dynamics of $\rho$ becomes
\begin{equation}\label{rhoz}
\begin{aligned}
\dot{\rho}=A_\rho \rho+B_\rho u+E_\rho v
\end{aligned}
\end{equation}
where 
\begin{align}
A_\rho=&\begin{bmatrix}
A_\zeta & \bf{0}\\
G_2CM & G_1
\end{bmatrix}, 
B_\rho=\begin{bmatrix}
B_\zeta \\
\bf{0}
\end{bmatrix}, 
E_\rho=\begin{bmatrix}
E_\zeta CX \\
G_2(CX+F)
\end{bmatrix}.
\end{align}

We call  \eqref{rhoz} an auxiliary system.  
The following result established in \cite{LinLORP} shows that the output-feedback output regulation problem for system \eqref{lisys2} can be converted to the state feedback  stabilization problem for the auxiliary  system \eqref{rhoz}.

\begin{thm}\label{thm2}
Under Assumptions \ref{ass1}-\ref{ass5}, \\
(i) The pair $(A_\rho, B_\rho)$ is stabilizable.\\
(ii) Let $K_\rho$ be any matrix such that $A_\rho + B_\rho K_\rho$ is Hurwitz and $L$ be such that $A- LC$ is Hurwitz. 
Then,  Problem \ref{LORP} is solved by the following dynamic output feedback controller:
\begin{equation}\label{uz2}
\begin{aligned}
u=&K_\rho \rho \\
\dot{\zeta}=&(I_{m+p}\otimes \mathcal{A}) \zeta+ B_\zeta u+E_\zeta y \\
\dot{z}=&G_1z+G_2e
\end{aligned}
\end{equation}
\end{thm}

The desired control gain $K_\rho$ can be obtained by solving a Riccati equation associated with the auxiliary system.
In fact, let {\color{black}$Q_\rho \in \mathbb{R}^{n_\rho \times n_\rho} \geq 0$ }be such that $(A_\rho, \sqrt{Q_\rho})$ is  observable and  define  an algebraic Riccati equation as follows:
\begin{equation}\label{AREMrho}
\begin{aligned}
A_\rho^TP_\rho^{*}+P_\rho^{*}A_\rho+Q_\rho-P_\rho^{*}B_\rho R^{-1}B_\rho^TP_\rho^{*}=0.
\end{aligned}
\end{equation}
Since $(A_\rho, B_\rho)$ is stabilizable and $(A_\rho, \sqrt{Q_\rho})$ is observable, \eqref{AREMrho} admits a unique positive definite solution $P_\rho^{*} $ \cite{kucera1972, Wonham}. Then, a stabilizing gain $K_\rho^{*}=-R^{-1}B_\rho^TP_\rho^{*}$ can be obtained by using the PI or VI approach to solve the \eqref{AREMrho} without knowing the parameters of the plant.

\section{Model-based Cooperative Output Regulation Problem}\label{modelBased}
{\color{black}Having summarized the existing results on a single-agent system whose regulation error is available to its controller, we now further consider the CORP for  a multi-agent system consisting of $N$ followers and one leader \cite{Su2012general}. The $N$ followers are described by 
\begin{align}
\begin{split}\label{follower}
\dot{x}_i&=Ax_i+Bu_i+E_iv\\
y_i&=Cx_i
\end{split}
\end{align}
where,  for $i=1,2,\cdots,N$,  $x_i\in \mathbb{R}^n, y_i \in \mathbb{R}^p$ and $u_i\in \mathbb{R}^m$ are the state, measurement output and control input of the $i^{th}$ agent, and $v\in \mathbb{R}^q$ is also generated by the exosystem \eqref{leader}. }

We define the tracking error of the $i^{th}$ subsystem as follows.
\begin{align} \label{error}
e_i=y_i-y_0=Cx_i+Fv
\end{align}
where $y_0=-Fv$ is the reference signal.

{\color{black}In our setting, the followers are homogeneous in the sense that they share the same matrices $A$, $B$ and $C$, but  the disturbance input matrices $E_i$ are allowed to differ from agent to agent, so that each follower can be affected by different disturbances.}

{\color{black}Like in \cite{Su2012general}, we treat  exosystem \eqref{leader}  and plant \eqref{follower} as  a leader-follower multi-agent system with $N+1$ agents where \eqref{leader} is the leader and the $N$ subsystems of \eqref{follower} are $N$ followers.  To describe the communication constraints of this leader-follower system, we define a digraph $\mathcal{G}=\{\mathcal{V}, \mathcal{E} \}$ where $\mathcal{V}=\{0,1,\cdots, N \}$ is the node set and $\mathcal{E} \subset \mathcal{V} \times \mathcal{V}$ is the edge set.
The node $0$ denotes the leader/exosystem \eqref{leader} and the remaining $N$ nodes denote the $N$ followers of \eqref{follower}.
For $i,j = 0, 1, \cdots,N$, $i \neq j$,  an edge from node $j$ to node $i$ is denoted by $(j, i)$. 
Let $\mathcal{N}_i = \{j | (j,i)\in \mathcal{E}\}$ which is called the neighbor set of node $i$, and let $\mathcal{N}_i^- = \mathcal{N}_i/\{0\}$. Let $\mathcal{A}_{\mathcal{G}}=[a_{ij}]\in \mathbb{R} ^{(N+1) \times (N+1) }$ be such that $a_{ij}>0$ if $(j,i)\in \mathcal{E} $ and otherwise $a_{ij}=0$, which is called the adjacency matrix of $\mathcal{G}$.
We assume $a_{0j}=0$ for $j=1,2,\cdots,N$  since there are no edges from any follower to the leader. $H=[h_{ij}]\in \mathbb{R}^{N\times N}, i=1,2,\cdots,N, j=1,2,\cdots,N$ is defined by $h_{ii}=\sum_{j=0}^{N} a_{ij}$ and $h_{ij}=-a_{ij}$ for all $i\neq j$.

We call a control law distributed if it satisfies the communication constraints \cite{Su2012general}, i.e.,  each follower only measures its own output and receives the outputs and the compensator states from its neighbors.
The cooperative output regulation problem is formulated as follows:}

\begin{pro}\label{CORP}
Given the plant \eqref{follower} and the exosystem \eqref{leader}, design a distributed control law $u_i$ such that the closed-loop system is exponentially stable with $v$ set to zero and, for $i=1,\cdots,N$, $\lim_{t \to \infty} e_i(t)=0$.
\end{pro}
To solve Problem \ref{CORP}, we need the following assumption:
\begin{assmp}\label{ass6}
The digraph $\mathcal{G}$ contains a directed spanning tree with the node 0 as its root.
\end{assmp}

\begin{rem}
The distributed dynamic state-feedback control law which solves Problem \ref{CORP} was first proposed in \cite{Su2012general} and further refined in \cite{LinCORPac}.  Specifically, under Assumptions \ref{ass1}, \ref{ass3}, \ref{ass5} and \ref{ass6}, there exist some constant matrices $K_1$ and $K_2$ such that the following control law solves Problem \ref{CORP}.
\begin{subequations} \label{statecontCORP}
\begin{align}
u_i=&\frac{K_1}{\sum_{j\in \mathcal{N}_i} a_{ij}}(\sum_{j\in \mathcal{N}_i^-}a_{ij}(x_i-x_j)+a_{i0} x_i)+K_2 \hat{z}_i\\
\dot{\hat{z}}_i=&G_1\hat{z}_i+G_2\hat{e}_{vi} \label{statecontCORPb} \\
\hat{e}_{vi}=&\frac{\sum_{j\in \mathcal{N}_i} a_{ij}(y_i-y_j)}{\sum_{j\in \mathcal{N}_i} a_{ij}}
\end{align}  
\end{subequations}
where,  for $i=1,2,\cdots,N$, $x_i \in \mathbb{R}^{n}$ and $z_i \in \mathbb{R}^{n_z}$. 
\end{rem}

On the basis of  \cite{LinLORP} and \cite{LinCORPac},  in what follows, we will further tackle  the output-based cooperative output regulation problem of  the multi-agent system \eqref{follower} by converting this problem to a state-based cooperative output regulation problem of an auxiliary multi-agent system. 
For this purpose, let $L$ be such that $(A-LC)$ is Hurwitz. Then,  for each subsystem of \eqref{follower}, we can construct 
a dynamic compensator as follows:
\begin{align}\label{zetai}
\dot{\zeta}_i= (I_{m+p}\otimes \mathcal{A}) \zeta_i+ B_\zeta u_i+E_\zeta y_i
\end{align}
where $\zeta_i \in \mathbb{R}^{(nm+np)}$ and $\mathcal{A},  B_\zeta, E_\zeta$ are as defined in \eqref{dyz}. 

Also, like the single-agent case, let $e_{x_i}(t)=M\zeta_i(t)+X_iv-x_i(t)$, where $X_i \in \mathbb{R}^{n \times q}$ is the unique solution to the following Sylvester equation:
\begin{align}\label{SylX}
X_iS=(A-LC)X_i+E_i
\end{align}

Before we show that $M\zeta_i(t)+X_iv$ converges to $x_i(t)$ exponentially, we recall the three equalities from Lemma 5 of \cite{LinLQR} as follows:
\begin{subequations}
\begin{align}
M(I_{m+p}\otimes \mathcal{A})=&(A-LC)M\\
M B_\zeta=& B\\
M E_\zeta=&L
\end{align}
\end{subequations}

Then,
\begin{align}\label{xXiv}
\dot{e}_{x_i}(t)=&M\dot{\zeta}_i(t)+X_i\dot{v}-\dot{x}_i(t)\notag \\
=&M(I_{m+p}\otimes \mathcal{A}) \zeta_i+ M B_\zeta u_i+M E_\zeta y_i+X_iSv \notag\\
&-Ax_i-Bu_i-E_iv\notag \\
=&(A-LC)(M\zeta_i(t)-x_i(t))+X_iSv-E_iv\notag \\
=&(A-LC)(M\zeta_i(t)+X_iv-x_i(t))
\end{align}
Thus, $M\zeta_i(t)+X_iv$ converges to $x_i(t)$ exponentially. {\color{black}The relation \eqref{xXiv} lays the foundation for compensating the disturbances.}

Substituting $x_i(t)=M\zeta_i(t)+X_iv-e_{x_i}(t)$ into \eqref{zetai} gives
\begin{equation}\label{zetai2}
\begin{aligned}
\dot{\zeta}_i=A_\zeta \zeta_i+B_\zeta u_i+E_\zeta CX_i v-E_\zeta C e_{x_i},
\end{aligned}
\end{equation}
{\color{black}which 
is called the auxiliary multi-agent system.}

To complete the conversion of the  output-based cooperative output regulation problem of the original system \eqref{follower} to the  state-based cooperative output regulation problem of the auxiliary multi-agent system,   we first establish the following Lemma.
\begin{lem}
Under Assumptions  \ref{ass1}-\ref{ass6}, there exists some matrices $K_\zeta$ and $K_z$ such that 
\begin{align}\label{Acr}
	A_c^\rho \triangleq \begin{bmatrix}
		I_N\otimes A_\zeta+(DH) \otimes (B_\zeta K_\zeta)  & I_N \otimes (B_\zeta K_z) \\
		(DH) \otimes (G_2 C M) & I_N\otimes G_1
	\end{bmatrix}
\end{align}
is Hurwitz, where $D=\mbox{block~diag}(\frac{1}{\sum_{j\in \mathcal{N}_1} a_{1j}}, \frac{1}{\sum_{j\in \mathcal{N}_2} a_{2j}}, \cdots, \frac{1}{\sum_{j\in \mathcal{N}_N} a_{Nj}})$.\\ 
\end{lem}

\begin{Prf}
The proof is motivated by the proof of Lemma 9.3 in \cite{Cai2022}.
Denote the eigenvalues of $DH$ by $\lambda_i , i = 1, \cdots, N$. Let $T_1$ be the nonsingular matrix such that $J_H=T_1 DH T_1^{-1}$ is the Jordan form of $DH$, which is an upper triangular matrix. Let $T_2=\begin{bmatrix}
T_1 \otimes I_{n_\zeta} & \bf{0}\\
\bf{0}  & T_1 \otimes I_{n_z}
\end{bmatrix}$. Then
\begin{equation}
\resizebox{\linewidth}{!}{$
\begin{aligned}
\bar{A}_c^\rho \triangleq T_2 A_c^\rho T_2^{-1} = \begin{bmatrix}
I_N \otimes A_\zeta+ J_H \otimes (B_\zeta K_\zeta)   & I_N \otimes (B_\zeta K_z) \\
J_H \otimes (G_2 C M) & I_N\otimes G_1
\end{bmatrix}
\end{aligned}$}
\end{equation}

Let $I_{N(n_\zeta+n_z)}=\col(R_1, \cdots, R_N ,W_1, \cdots ,W_N)$ where $R_i \in \mathbb{R}^{n_\zeta \times (N(n_\zeta+n_z))}$ and $W_i \in \mathbb{R}^{n_z \times (N(n_\zeta+n_z))}$ for $i = 1, \cdots, N$. Let $T_3 = \col(R_1,W_1, \cdots ,R_N ,W_N )$, which is nonsingular. Then $\hat{A}_c^\rho \triangleq T_3 \bar{A}_c^\rho T_3^{-1}$ is an upper block triangular matrix whose diagonal blocks are
\begin{equation}
\begin{aligned}
\hat{A}_{ci}^\rho = \begin{bmatrix}
A_\zeta+ \lambda_i B_\zeta K_\zeta  & B_\zeta K_z \\
\lambda_i G_2 C M & G_1
\end{bmatrix}, i = 1, \cdots, N.
\end{aligned}
\end{equation}
Under Assumption \ref{ass6}, by Lemma 2.1 of \cite{Cai2022}, for all $i = 1, \cdots, N$, $\lambda_i$ has positive real part. Let $T_{4i}=\begin{bmatrix}
I_{n_\zeta} & \bf{0}\\
\bf{0} & \lambda_i^{-1} I_{n_z}
\end{bmatrix}$. Then $\tilde{A}_{ci}^\rho \triangleq T_{4i} \hat{A}_{ci}^\rho T_{4i}^{-1}= \begin{bmatrix}
A_\zeta+ \lambda_i B_\zeta K_\zeta  & \lambda_i  B_\zeta K_z \\
G_2 C M & G_1
\end{bmatrix}$. Therefore, $A_c^\rho$ is Hurwitz if and only if, for all $ i = 1, \cdots, N$, $\tilde{A}_{ci}^\rho$ are Hurwitz.

By Theorem \ref{thm2}, under Assumptions \ref{ass1}-\ref{ass6}, the pair $(A_\rho, B_\rho)$ is stabilizable. Thus, the Riccati Equation
\begin{align}\label{Ricca2}
	A_\rho^TP_\rho+P_\rho A_\rho+I_{n_\rho}-P_\rho B_\rho B_\rho^TP_\rho=0.
\end{align}
admits a unique positive definite solution $\bar{P}^*_\rho$.
By Lemma 2.12 of \cite{Cai2022}, any control gain 
\begin{align}\label{gain2}
	[K_\zeta,K_z]\triangleq K_\rho=-\omega^{-1} B_\rho^T\bar{P}^*_\rho
\end{align}
with $0<\omega \leq  2\text{Re}(\lambda_i), \forall \lambda_i\in \sigma(DH), i=1,\cdots,N$, makes $\tilde{A}_{ci}^\rho$ Hurwitz. Thus, $A_c^\rho$ is Hurwitz.

\end{Prf}

We are now ready to present the following main result.
\begin{thm}\label{thm3}
Under Assumptions \ref{ass1}-\ref{ass6}, any control gain $(K_\zeta, K_z)$ that makes $A_c^\rho$ Hurwitz is such that the following control law solves Problem \ref{CORP}.
\begin{align}
\begin{split} \label{controller2}
u_i=&\frac{K_{\zeta}}{\sum_{j\in \mathcal{N}_i} a_{ij}}(\sum_{j\in \mathcal{N}_i^-}a_{ij}(\zeta_i-\zeta_j)+a_{i0}\zeta_i)+K_z \hat{z}_i\\
\dot{\zeta}_i=&(I_{m+p}\otimes \mathcal{A}) \zeta_i+ B_\zeta u_i+E_\zeta y_i\\
\dot{\hat{z}}_i=&G_1\hat{z}_i+G_2\hat{e}_{vi}\\
\hat{e}_{vi}=&\frac{\sum_{j\in \mathcal{N}_i} a_{ij}(y_i-y_j)}{\sum_{j\in \mathcal{N}_i} a_{ij}}
\end{split}
\end{align}
\end{thm}

\begin{Prf}
Let $\hat{x}=\col (x_1,\cdots,x_N), \hat{\zeta}=\col (\zeta_1,\cdots,\zeta_N), \hat{X}=\col (X_1 ,\cdots, X_N), \hat{e}_x=\col (e_{x_1} ,\cdots, e_{x_N}), \hat{u}=\col (u_1,\cdots,u_N), \hat{e}_v=\col (\hat{e}_{v1} ,\cdots,\hat{e}_{vN}), \hat{z}=\col(\hat{z}_1 ,\cdots,\hat{z}_N), \hat{E}=\col(E_1,\cdots,E_N)$. 

Let $\hat{x}_c=\col (\hat{x},\hat{\zeta},\hat{z})$. The dynamics of the closed-loop system is given as follows: 
\begin{subequations}
\begin{align}
\dot{\hat{x}}_c=&\hat{A}_c \hat{x}_c+\hat{B}_c v\\
\hat{e}_v =&\hat{C}_c \hat{x}_c +\hat{D}_c v
\end{align}
\end{subequations}
where 
\begin{equation}
\resizebox{\linewidth}{!}{$
\begin{aligned}
\hat{A}_c=&\begin{bmatrix}
I_N \otimes A & (DH) \otimes (BK_\zeta) & I_N \otimes (BK_z) \\
I_N \otimes (E_\zeta C) & I_{N(m+p)} \otimes \mathcal{A}+(DH) \otimes (B_\zeta K_\zeta) & I_N \otimes (B_\zeta K_z) \\
(DH) \otimes (G_2C) & \bf{0} & I_N \otimes G_1
\end{bmatrix},\\
\hat{B}_c=&\begin{bmatrix}
\hat{E}\\
\bf{0}\\
(DH\bold{1}_N)\otimes (G_2F)
\end{bmatrix},
\hat{C}_c=\begin{bmatrix}
(DH)\otimes C &\bf{0} &\bf{0}
\end{bmatrix},\\
\hat{D}_c=&(DH\bold{1}_N)\otimes F.
\end{aligned}$}
\end{equation}

We will show that $\hat{A}_c$ is Hurwitz. In fact, let $T_5=\begin{bmatrix}
I_N \otimes I_n & -I_N \otimes M & {\bf 0}\\
{\bf 0}  & I_N \otimes I_{n_\zeta} &   {\bf 0} \\
{\bf 0} & {\bf 0} & I_N \otimes I_{n_z}
\end{bmatrix}$, 
which is nonsingular. Then

\begin{equation}
\resizebox{\linewidth}{!}{$
\begin{aligned}
\tilde{A}_c \triangleq &T_5 \hat{A}_c T_5^{-1}\\
=&\begin{bmatrix}
	I_N \otimes (A-LC) &\bf{0}  & \bf{0} \\
	I_N \otimes (E_\zeta C) & I_N\otimes A_\zeta+(DH) \otimes (B_\zeta K_\zeta)  & I_N \otimes (B_\zeta K_z) \\
	(DH) \otimes (G_2C) & 	(DH) \otimes (G_2 C M) & I_N\otimes G_1
\end{bmatrix}
\end{aligned}$}
\end{equation}
Since $A-LC$ and $A_c^\rho=\begin{bmatrix}
	I_N\otimes A_\zeta+(DH) \otimes (B_\zeta K_\zeta)  & I_N \otimes (B_\zeta K_z) \\
	(DH) \otimes (G_2 C M) & I_N\otimes G_1
\end{bmatrix}$ are Hurwitz, $\hat{A}_c$ is Hurwitz which implies the closed-loop system is exponentially stable with $v$ set to zero. 

Since $\hat{A}_c$ is Hurwitz,  the following Sylvester equation has a unique solution $\hat{X}_c$.
\begin{align}
\hat{X}_c S &= \hat{A}_c \hat{X}_c + \hat{B}_c   \label{ire1cc12}
\end{align}
Partition $\hat{X}_c =\col (\hat{X}, Z, \tilde{Z}) $  with $\hat{X} \in \mathbb{R}^{(Nn) \times q} $, $Z \in \mathbb{R}^{(Nn(p+m)) \times q}$, and $\tilde{Z} \in \mathbb{R}^{(Nn_z) \times q}$.

Then the Sylvester equation  \eqref{ire1cc12}  implies the following 
\begin{subequations}\label{ire1oxy}
\begin{align}
\hat{X} S=& (I_N \otimes A) \hat{X} + ((DH) \otimes (BK_\zeta)) Z \notag\\
&+(I_N \otimes (BK_z)) \tilde{Z} + \hat{E} \label{ire1oaxy}\\
Z S=& (I_N \otimes (E_\zeta C)) \hat{X} +(I_{N(m+p)} \otimes \mathcal{A}\notag \\
 &+(DH) \otimes (B_\zeta K_\zeta))Z+ (I_N \otimes (B_\zeta K_z)) \tilde{Z} \label{ire1obxy}\\
\tilde{Z} S=& (I_N \otimes G_1) \tilde{Z}+ (I_N \otimes G_2) V'   \label{ire1ocxy}
\end{align}
\end{subequations}
where 
\begin{equation*} 
V'= \hat{C}_c \hat{X}_c +\hat{D}_c
\end{equation*}

By Lemma \ref{lem1x}, $V'=0$, which implies
\begin{equation} \label{ire2o}
0=\hat{C}_c \hat{X}_c +\hat{D}_c
\end{equation}

Let $\tilde{x}_c=\hat{x}_c-\hat{X}_c v$. Then using \eqref{ire1oxy} and \eqref{ire2o} gives
\begin{equation}
\begin{aligned}
\dot{\tilde{x}}_c=&\hat{A}_c \tilde{x}_c\\
\hat{e}_v=&\hat{C}_c \tilde{x}_c
\end{aligned}
\end{equation}
Since $\hat{A}_c$ is Hurwitz, $\tilde{x}_c$ and $\hat{e}_v$ tend to zero exponentially.

Let $\hat{e}=\col (e_{1} ,\cdots, e_{N})$.  Since
\begin{equation}
	\begin{aligned}
		\hat{e}_{vi}=&\frac{\sum_{j\in \mathcal{N}_i} a_{ij}(y_i-y_j)}{\sum_{j\in \mathcal{N}_i} a_{ij}}\\
		=&\frac{\sum_{j\in \mathcal{N}_i^-}a_{ij}(e_i-e_j)+a_{i0}e_i}{\sum_{j\in \mathcal{N}_i} a_{ij}},
	\end{aligned}
\end{equation}
we have $\hat{e}_{v}=(DH \otimes I_p)\hat{e}$. By Assumption \ref{ass6}, $D$ and $H$ are nonsingular. Thus, $\hat{e}_v$ tends to zero exponentially,  implying $\hat{e}$ tends to zero exponentially. The proof is complete.
\end{Prf}

{\color{black}\begin{rem}
The last three equations in \eqref{controller2} can be implemented without the knowledge of the system matrices $A$, $B$, $C$, $F$, and $E_i$. In Section~\ref{modelFree}, we will show  that the feedback gains $K_\zeta$ and $K_z$ in the first equation can be  learned directly from measured input-output data, yielding a model-free implementation of the output-feedback control law \eqref{controller2}.
\end{rem}}

\section{Model-free Cooperative Output Regulation Problem}\label{modelFree}
In this section, we will apply adaptive dynamic programming to solve the Riccati Equation \eqref{Ricca2} without knowing the plant parameters $A$, $B$, $C$, $E_i$, and $F$. 

By \eqref{controller2}, the dynamics of $\rho_i=\col (\zeta_i, \hat{z}_i) \in \mathbb{R}^{n_\rho}$ becomes
\begin{equation}\label{aug2}
	\begin{aligned}
		\dot{\rho}_i=\begin{bmatrix}
			\dot{\zeta}_i\\
			\dot{\hat{z}}_i
		\end{bmatrix}=&\begin{bmatrix}
			A_\zeta & \bf{0}\\
			G_2CM & G_1
		\end{bmatrix}\begin{bmatrix}
			\zeta_i\\
			\hat{z}_i
		\end{bmatrix}+\begin{bmatrix}
			B_\zeta \\
			\bf{0}
		\end{bmatrix}u_i 
		+\begin{bmatrix}
			E_\zeta CX_i \\
			G_2CX_i
		\end{bmatrix}v\\
		&-\begin{bmatrix}
			E_\zeta C\\
			G_2C
		\end{bmatrix}e_{x_i}
		-\begin{bmatrix}
			\bf{0}\\
			\frac{\sum_{j\in \mathcal{N}_i} a_{ij}G_2y_j}{\sum_{j\in \mathcal{N}_i} a_{ij}}
		\end{bmatrix}\\
		=&A_\rho \rho_i+B_\rho u_i +D_\rho X_iv-D_\rho e_{xi}-\gamma_i
	\end{aligned}
\end{equation}
where $D_\rho=\begin{bmatrix}
	E_\zeta C\\
	G_2C
\end{bmatrix}$, $\gamma_i=\begin{bmatrix}
	\bf{0}\\
	\frac{\sum_{j\in \mathcal{N}_i} a_{ij}G_2y_j}{\sum_{j\in \mathcal{N}_i} a_{ij}}
\end{bmatrix}$.

Since $e_{xi}$ decays to 0 exponentially, the terms $D_\rho e_{xi}$ in \eqref{aug2} can be ignored after some sufficient large $t_0>0$. Thus, when $t\geq t_0$,
\begin{equation}\label{aug4}
	\begin{aligned}
		\dot{\rho}_i=A_\rho \rho_i+B_\rho u_i +D_\rho X_iv-\gamma_i
	\end{aligned}
\end{equation}

Thus, we can relate \eqref{aug4} to the Riccati equation \eqref{Ricca2}. Based on the solution $\bar{P}^*_\rho$ to \eqref{Ricca2}, it is possible to obtain a stabilizing gain $K_\rho=-\omega^{-1} B_\rho^T\bar{P}^*_\rho$ without knowing the parameters of the plant.

In the following, we will apply both  PI and VI approaches to learn the feedback control gain $[K_\zeta, K_z]$, respectively. Let us first introduce the following notation. For any vectors $a$, $b$ and any integer $s\in \mathbb{N}_+$, let
	\begin{equation} \label{newdefi}
		\begin{aligned}
			\delta _a=&[\text{vecv}(a(t_1))-\text{vecv}(a(t_0)), \cdots ,\\ &\text{vecv}(a(t_s))-\text{vecv}(a(t_{s-1}))]^T\\
			I_{aa}=&[\int_{t_0}^{t_1}\text{vecv}(a)d\tau , \int_{t_1}^{t_2}\text{vecv}(a) d\tau, \cdots , \int_{t_{s-1}}^{t_s}\text{vecv}(a) d\tau]^T\\
			\Gamma_{ab}=&[\int_{t_0}^{t_1}a\otimes b d\tau , \int_{t_1}^{t_2}a\otimes b d\tau, \cdots , \int_{t_{s-1}}^{t_s}a\otimes b d\tau]^T
		\end{aligned}
\end{equation}

\subsection{PI-based data-driven algorithm}
{\color{black} As  \eqref{Ricca2} is nonlinear,   a model-based PI approach for obtaining $\bar{P}^*_\rho$ is given by solving the following equations \cite{Kleinman1968}:
	\begin{subequations}\label{aleq1sin}
		\begin{align}
			0&=(A^{\rho_i}_k)^T P^{\rho_i}_{Pk} +P^{\rho_i}_{Pk} A^{\rho_i}_k +I_{n_\rho}+(K^{\rho_i}_{Pk})^T K^{\rho_i}_{Pk}\\
			K^{\rho_i}_{P(k+1)}&=-B_\rho^TP^{\rho_i}_{Pk} \label{aleq1sin2},
		\end{align}
	\end{subequations}
	where $A^{\rho_i}_k\triangleq A_\rho+B_\rho K^{\rho_i}_{Pk}$, $k=0,1,\cdots$, and $K^{\rho_i}_{P0}$ is such that $A^{\rho_i}_0 $ is a Hurwitz matrix.  Algorithm \eqref{aleq1sin}  guarantees the following properties for $k\in \mathbb{N}$:
	\begin{enumerate}
		\item $\sigma(A^{\rho_i}_k) \subset \mathbb{C}_-$;
		\item $\bar{P}^*_\rho \leq P^{\rho_i}_{P(k+1)} \leq P^{\rho_i}_{Pk}$;
		\item $\lim\limits_{k\to \infty} K^{\rho_i}_{Pk}=-B_\rho^T \bar{P}^*_\rho,\lim\limits_{k\to \infty}P^{\rho_i}_{Pk}=\bar{P}^*_\rho$.
	\end{enumerate}
	
	We now derive PI algorithm for \eqref{aug4} based on the treatment of \cite{Jiang2012}.
 Rewrite \eqref{aug4} as follows: 
	\begin{equation}\label{aug5}
		\begin{aligned}
			\dot{\rho}_i=&A_\rho \rho_i+B_\rho u_i +D_\rho X_iv-\gamma_i\\
			=&A^{\rho_i}_k \rho_i+B_\rho(u_i- K^{\rho_i}_{Pk} \rho_i)+D_\rho X_iv-\gamma_i
		\end{aligned}
	\end{equation}
	
	From \eqref{aleq1sin} and \eqref{aug5}, we obtain
	\begin{equation}\label{PIlinear}
		\begin{aligned}
			&|\rho_i(t+\delta t)|_{P^{\rho_i}_{Pk}}-|\rho_i(t)|_{P^{\rho_i}_{Pk}}\\
			=&\int_{t}^{t+\delta t} (-|\rho_i|_{I_{n_\rho}}-\rho_i^T (K^{\rho_i}_{Pk})^T K^{\rho_i}_{Pk} \rho_i\\
			&-2 \rho_i^T  (K^{\rho_i}_{Pk})^T B_\rho^TP^{\rho_i}_{Pk} \rho_i  +2 u_i^T B_\rho^TP^{\rho_i}_{Pk} \rho_i \\
			&+2 v^T X_i^T D_\rho^TP^{\rho_i}_{Pk} \rho_i -2 \gamma_i^T P^{\rho_i}_{Pk} \rho_i ) d \tau
		\end{aligned}
	\end{equation}  
	
	Note that there exists a constant matrix $N_{n_\rho}\in \mathbb{R}^{{n_\rho}^2\times \frac{{n_\rho}({n_\rho}+1)}{2}}$ such that $N_{n_\rho}\text{vecs}(P^{\rho_i}_{Pk})=\text{vec}(P^{\rho_i}_{Pk})$.
	Since $B_\rho$ is known, \eqref{newdefi} and \eqref{PIlinear} imply
	\begin{equation}\label{linear equationPI}
		\begin{aligned}
			\Psi^{\rho_{i}}_{Pk}\begin{bmatrix}
				\text{vecs}(P_{Pk}^{\rho_{i}})\\
				\text{vec}(X_i^T D_\rho^TP_{Pk}^{\rho_{i}})
			\end{bmatrix}=\Phi_{Pk}^{\rho_{i}}
		\end{aligned}
	\end{equation}
	where 
\begin{equation}
\resizebox{\linewidth}{!}{$
\begin{aligned}
\Psi_{Pk}^{\rho_{i}}=&[\delta_{\rho_{i}}+2(\Gamma_{\rho_i\rho_i} (I_{n_\rho} \otimes(K^{\rho_i}_{Pk})^T B_\rho^T)-\Gamma_{\rho_i u_i}(I_{n_\rho} \otimes B_\rho^T)+\Gamma_{\rho_i \gamma_i})N_{n_\rho}\\
&-2\Gamma_{\rho_i v}]\\ 
\Phi_{Pk}^{\rho_{i}}=&-\Gamma_{\rho_{i} \rho_{i}}\text{vec}(I_{n_\rho})-\Gamma_{\rho_{i} \rho_{i}}\text{vec}((K^{\rho_i}_{Pk})^T K^{\rho_i}_{Pk} )
\end{aligned}$}
\end{equation}
	The solvability of \eqref{linear equationPI} is guaranteed by the following lemma.
	\begin{lem}\label{lem3}
		The matrix $\Psi^{\rho_{i}}_{Pk}$ has full column rank for $k\in\mathbb{N}$, if
		\begin{align}\label{rankconpiz}
			\textup{rank}([I_{\rho_{i} \rho_{i}}, \Gamma_{\rho_i v}])=& \frac{n_{\rho}(n_{\rho}+1)}{2}+qn_{\rho}.
		\end{align}
	\end{lem}
	\begin{Prf}
		The Proof of this Lemma is similar to Lemma 6 of \cite{Jiang2012}. 
		To prove Lemma \ref{lem3}, it is equivalent to prove that 
		\begin{equation}\label{PIproof1}
			\begin{aligned}
				\Psi^{\rho_{i}}_{Pk} Y_i=\bf{0} 
			\end{aligned}
		\end{equation}
		has only the trivial solution $Y_i={\bf 0}$. We prove it by contradiction. Assume $Y_i=\col(Y_{i1}, Y_{i2}) \in \mathbb{R}^{(\frac{n_{\rho}(n_{\rho}+1)}{2}+qn_{\rho})}$ is a nonzero solution of \eqref{PIproof1}, where $Y_{i1} \in \mathbb{R}^{\frac{n_{\rho}(n_{\rho}+1)}{2}}$ and $Y_{i2} \in \mathbb{R}^{qn_{\rho}}$. Then, a symmetric matrix $\hat{Y}_{i1}  \in \mathbb{R}^{n_{\rho} \times n_{\rho}}$ and a matrix $\hat{Y}_{i2}  \in \mathbb{R}^{q \times n_{\rho}}$ can be uniquely determined such that $Y_{i1}=\text{vecs}(\hat{Y}_{i1})$ and $Y_{i2}=\text{vec}(\hat{Y}_{i2})$.
		
		By \eqref{PIlinear}, we have 
		\begin{equation}
			\begin{aligned}
				\Psi^{\rho_{i}}_{Pk} Y_i=&I_{\rho_{i} \rho_{i}} \text{vecs}((A^{\rho_i}_k)^T \hat{Y}_{i1}+\hat{Y}_{i1} A^{\rho_i}_k)\\
				&+2\Gamma_{\rho_i v} \text{vec}(X_i^T D_\rho^T \hat{Y}_{i1}-\hat{Y}_{i2})
			\end{aligned}
		\end{equation}
		Under the rank condition \eqref{rankconpiz}, we can conclude that 
		\begin{subequations}
			\begin{align}
				(A^{\rho_i}_k)^T \hat{Y}_{i1}+\hat{Y}_{i1} A^{\rho_i}_k=& {\bf 0} \label{PIproof2} \\
				X_i^T D_\rho^T \hat{Y}_{i1} -\hat{Y}_{i2} =& {\bf 0}  \label{PIproof3}
			\end{align}
		\end{subequations}
		
		Since \eqref{PIproof2} is a Lyapunov equation with $A^{\rho_i}_k$ being Hurwitz for all  $k \in \mathbb{N}$, $\hat{Y}_{i1} = {\bf 0}$. Substituting $\hat{Y}_{i1} = {\bf 0}$ into \eqref{PIproof3} gives $\hat{Y}_{i2} = {\bf 0}$, which contradicts with the fact that $Y_i \neq {\bf 0}$. Therefore, $\Psi^{\rho_{i}}_{Pk}$ must have full column rank for all $k \in \mathbb{N}$. The proof is complete.
	\end{Prf}
	
	Thus, by iteratively solving \eqref{linear equationPI} and \eqref{aleq1sin2}, we can obtain the approximation to $-B_\rho^T\bar{P}^*_\rho$.
	The PI algorithm is shown in Algorithm \ref{algpi}.
	\begin{algorithm}
		\caption{{\color{black}Model-free} PI Algorithm for solving \eqref{Ricca2}}\label{algpi}
		\begin{algorithmic}[1]
			\State Find a feedback gain $K^{\rho_i}_{P0}$ is such that $A^{\rho_i}_0 \triangleq A_\rho+B_\rho K^{\rho_i}_{P0}$ is Hurwitz. Apply an initial input $u_i^0=K^{\rho_i}_{P0}\rho_i+\delta$ with exploration noise $\delta$. Choose a proper $t_0>0$ such that $||e_{xi}||$ is small enough.
			\State {\color{black}Collect} data from $t_0$ until the rank condition \eqref{rankconpiz} is satisfied. $k\leftarrow 0$.
			\Repeat
			\State Solve $P^{\rho_i}_{Pk}$ from \eqref{linear equationPI}. $K^{\rho_i}_{P(k+1)}=-B_\rho^TP^{\rho_i}_{Pk} $. $k\leftarrow k+1$.
			\Until{$||P^{\rho_i}_{Pk}-P^{\rho_i}_{P(k-1)}||<\varepsilon$ with a sufficiently small constant $\varepsilon>0$}.
			\State Obtain $-B_\rho^TP^{\rho_i}_{Pk}$, the approximation to $-B_\rho^T\bar{P}^*_\rho$. 
		\end{algorithmic}
\end{algorithm}

\begin{rem} \label{remnod}
A special case of our problem where $E_i=0$ was considered in \cite{Chen2023}. {\color{black}The method given in \cite{Chen2023} cannot handle the disturbance.}
 Even for this special case, our approach  makes two major improvements. First, 
 instead of using the dynamic compensator $z_i$,  \cite{Chen2023} uses  the following dynamic compensator:
	\begin{align}
		\dot{r}_i=G_1r_i+G_2e_{yi}-G_2y_i
	\end{align}
	where $e_{yi}$ is user-defined free variable with a dimension of $p$ and can be an exploration noise for learning process. 
Nevertheless, \cite{Chen2023} needs to  estimate the whole state $\mbox{col}(x_i,r_i)$ while we only need to estimate the state $x_i$ since the dynamics of $z_i$ is  already known. Thus, the dimension of our control law is much smaller. Second, by taking advantage of the fact that $B_\rho$ is known, we only need to solve a sequence of equations with much smaller dimension. To be specific, the approach in \cite{Chen2023} needs to solve a sequence of equations with $\frac{n_{\beta}(n_{\beta}+1)}{2}+(m+p)n_\beta$ unknown variables where  $n_\beta=(n+n_z)m+2(n+n_z)p$. As a result, the approach in \cite{Chen2023} 
requires the satisfaction of the following rank condition:
	\begin{align}\label{rankChen}
		\textup{rank}([I_{\beta \beta}, \Gamma_{\beta u}, \Gamma_{\beta e_{yi}}])=& \frac{n_{\beta}(n_{\beta}+1)}{2}+(m+p)n_\beta
	\end{align}
Clearly, the number of the unknown variables in \cite{Chen2023} is much larger than the number of the unknown variables here and 
the rank condition  in \eqref{rankChen} is also more stringent than \eqref{rankconpiz}. For a simple comparison, consider a case with $n=5, m=5, p=1, q=4, n_\rho=34, n_\beta=63$. Table \ref{tab2} compares the computational complexity of the algorithm proposed in \cite{Chen2023} and our algorithm.
	
	\begin{table}[!ht]
		\caption{Comparison of rank condition}\label{tab2}
		\center
		\begin{tabular}{|c|c|p{3cm}|}\hline
			Method & Equation labels & The number of the unknown variables \\ \hline
			Algorithm in \cite{Chen2023} & \eqref{rankChen} & 2394 \\
			\hline
			Our algorithm & \eqref{rankconpiz} &   731  \\
			\hline  		
		\end{tabular}
	\end{table}
\end{rem}

\subsection{VI-based data-driven algorithm}

The PI algorithm has a drawback that it needs an initial feedback gain $K^{\rho_i}_{P0}$ to make $A^{\rho_i}_0 \triangleq A_\rho+B_\rho K^{\rho_i}_{P0}$ Hurwitz.
To overcome this difficulty, we can further consider VI algorithm, which was first developed in \cite{Bian2016} for dealing with the LQR problem and 
is described as follows.
Let $H_{Vk}^{\rho_i}=A_\rho^TP_{Vk}^{\rho_i}+P_{Vk}^{\rho_i} A_\rho$, $K_{Vk}^{\rho_i}=-B_\rho^TP_{Vk}^{\rho_{i}}$, where $P_{Vk}^{\rho_i}$ is the approximation to $\bar{P}^*_\rho$ in the $k$th iteration for agent $i$. Integrating $\frac{d (\rho_i^T (t) {{P}^{\rho_i}_{Vk}} \rho_i(t))}{dt}$ along the solution of \eqref{aug4} gives
\begin{equation}\label{RZIRLi1}
	\begin{aligned}
		&|\rho_{i}(t+\delta t)|_{P_{Vk}^{\rho_{i}}}-|\rho_{i}(t)|_{P_{Vk}^{\rho_{i}}}\\
		=&\int_{t}^{t+\delta t} ( |\rho_{i}|_{H_{Vk}^{\rho_i}}+ 2u_i^T B_\rho^TP_{Vk}^{\rho_{i}}\rho_{i}+2 v^T X_i^T D_\rho^TP_{Vk}^{\rho_{i}} \rho_{i}\\
		&-2\gamma_i^T P_{Vk}^{\rho_{i}}\rho_{i}) d\tau
	\end{aligned}
\end{equation}

Since $B_\rho$ is known, \eqref{RZIRLi1} and \eqref{newdefi} imply
\begin{equation}\label{linear equationRi}
	\begin{aligned}
		\Psi^{\rho_{i}}_{V}\begin{bmatrix}
 			\text{vecs}(H_{Vk}^{\rho_i})\\
			\text{vec}(X_i^T D_\rho^TP_{Vk}^{\rho_{i}})
		\end{bmatrix}=\Phi_{Vk}^{\rho_{i}}
	\end{aligned}
\end{equation}
where 
\begin{equation}
	\begin{aligned}
		\Psi_V^{\rho_{i}}&=[I_{\rho_{i} \rho_{i}}, 2\Gamma_{\rho_i v}]\\ 
		{\color{black}\Phi_{Vk}^{\rho_{i}}}&=\delta_{\rho_{i}}\text{vecs}(P_{Vk}^{\rho_{i}})-2(\Gamma_{\rho_{i} (B_\rho u_i)}-\Gamma_{\rho_{i} \gamma_i})\text{vec}(P_{Vk}^{\rho_{i}})
	\end{aligned}
\end{equation}

The solvability of \eqref{linear equationRi} is guaranteed by the following lemma.
\begin{lem} \label{rankVI2}
	The matrix $\Psi_V^{\rho_{i}}$ has full column rank if
	\begin{align}\label{rank2}
		\textup{rank}([I_{\rho_{i} \rho_{i}}, \Gamma_{\rho_i v}])=& \frac{n_{\rho}(n_{\rho}+1)}{2}+qn_{\rho}.
	\end{align}
\end{lem}

The VI algorithm for approximating $-B_\rho^T \bar{P}^*_\rho$ is summarized in Algorithm \ref{vialg2}, {\color{black}where $\epsilon_k$  is a series of time steps satisfying
	\begin{align}
		\epsilon_k>0, \; \sum_{k=0}^{\infty}\epsilon_k=\infty, \; \sum_{k=0}^{\infty}\epsilon_k^2<\infty,
	\end{align} $\{{B}_j\}_{j=0}^{\infty}$ is a collection of bounded subsets in $\mathcal{P}^{n_\rho}$ satisfying
	\begin{align}
		{B}_j\subseteq {B}_{j+1}, \; j\in \mathbb{N}, \; \lim\limits_{j\to \infty}{B}_j=\mathcal{P}^{n_\rho}
	\end{align}
	and $\varepsilon>0$ is some small real number for determining the convergence criterion.}

\begin{algorithm} 
	\caption{{\color{black}Model-free} VI Algorithm for solving \eqref{Ricca2}} \label{vialg2}
	\begin{algorithmic}[1]
		\State Apply any locally essentially bounded initial input $u_i^0$.
		Choose a proper $t_0 > 0$ such that $\|e_{x_i}\|$ is small enough.
		{\color{black}Collect data} from $t_0$ until the rank condition \eqref{rank2} is satisfied.
		\State Choose $P_{V0}^{\rho_{i}}=(P_{V0}^{\rho_{i}})^T>0$. $k,j \gets 0$
		\Loop
		\State Substitute $P_{Vk}^{\rho_{i}}$ into \eqref{linear equationRi} to solve $H_{Vk}^{\rho_{i}}$.
		\State \begin{equation}\label{A2}
			\begin{aligned}
				\tilde{P}_{V(k+1)}^{\rho_{i}} \gets P_{Vk}^{\rho_{i}}+\epsilon_k(H_{Vk}^{\rho_{i}}+I_{n_{\rho}}-P_{Vk}^{\rho_{i}} B_\rho B_\rho^TP_{Vk}^{\rho_{i}})\\
			\end{aligned}
		\end{equation}
		\If{$\tilde{P}_{V(k+1)}^{\rho_{i}} \notin B_j $}
		\State $P_{V(k+1)}^{\rho_{i}} \gets P_{V0}^{\rho_{i}}$. $j \gets j+1$.
		\ElsIf{$||\tilde{P}_{V(k+1)}^{\rho_{i}}-P_{Vk}^{\rho_{i}}||/\epsilon_k<\varepsilon$}
		\State \textbf{return} $-B_\rho^TP_{Vk}^{\rho_{i}}$ as an approximation to $-B_\rho^T\bar{P}^*_\rho$
		\Else
		\State $P_{V(k+1)}^{\rho_{i}} \gets \tilde{P}_{V(k+1)}^{\rho_{i}}$
		\EndIf
		\State $k \gets k+1$
		\EndLoop
	\end{algorithmic}
\end{algorithm}

\begin{rem} \label{rem6}
	In both PI and VI algorithms, the quantity $\Gamma_{\rho_i v}$ depends on the exogenous signal $v$. Nevertheless, under Assumption \ref{ass5},  we can always assume $v$ is known.
	In fact, as pointed out in Lemma 3.2 of \cite{LinCORP}, under Assumption \ref{ass5}, there exist a known vector $\hat{v} (t)$, a known matrix $\hat{S}$ whose characteristic polynomial is equal to the minimal polynomial of $S$, and an unknown vector $G$ depending on $v (0)$ such that,
	\begin{align}
		\dot{\hat{v}} = \hat{S} \hat{v},~~ v(t) =G \hat{v}(t), ~~ \forall t \geq 0
	\end{align}
	As a result, equations \eqref{follower} and \eqref{error} can be recast as follows:
	\begin{equation}\label{lisys2re}
		\begin{aligned}
			\dot{x}_i=&Ax_i+Bu_i+E_i G \hat{v} \\
			y_i=&Cx_i\\
			e_i=&Cx_i+F G \hat{v}
		\end{aligned}
	\end{equation}
	where $\hat{v}$ is known. To save  notation, without loss of generality, in this paper, we assume the exogenous signal $v$ in \eqref{follower} and \eqref{error} is known.
\end{rem}

\section{Numerical Examples}\label{eg}
In this section, we use an example to illustrate the effectiveness of our control law. 
Let us consider a multi-agent system with four followers as follows.

\begin{equation}\nonumber
	\begin{aligned}
		&A=\begin{bmatrix}
			0 & 1\\
			0 & 0
		\end{bmatrix},
		B=\begin{bmatrix}
			0\\
			1
		\end{bmatrix},
		E_i=\begin{bmatrix}
			0.2i & 0\\
			0 & 0.1i
		\end{bmatrix}\\
		&C=\begin{bmatrix}
			1 & 0
		\end{bmatrix},
		F=\begin{bmatrix}
			3 & 5
		\end{bmatrix},
		S=\begin{bmatrix}
			0 & 1\\
			-1 & 0
		\end{bmatrix}.
	\end{aligned}
\end{equation}

Let $L=\mbox{col}(13, 42)$, which is such that $\lambda(A-LC)=\{-6,-7\}$. Also, we have
\begin{equation}\nonumber
	\begin{aligned}
		G_1=\begin{bmatrix}
			0 & 1\\
			-1 & 0
		\end{bmatrix},
		G_2=\begin{bmatrix}
			0 \\
			1
		\end{bmatrix}.
	\end{aligned}
\end{equation}

The communication digraph is shown in Fig. \ref{digraph}. It can be verified that {\color{black}the digraph $\mathcal{G}$} satisfies Assumption \ref{ass6}. The matrices $\mathcal{A}_{\mathcal{G}}$ and $H$ of the digraph  $\mathcal{G}$ are given by
\begin{align*}
	\mathcal{A}_{\mathcal{G}}=\begin{bmatrix}
		0& 0& 0& 0 & 0\\
		1& 0& 0& 0 & 0\\
		0& 1& 0& 0 & 1\\
		1& 1& 1& 0 & 0\\
		0& 0&  1& 1 & 0
	\end{bmatrix},
	H=\begin{bmatrix}
		1 & 0& 0& 0 \\
		-1 & 2& 0& -1 \\
		-1& -1& 3& 0 \\
		0 & -1& -1& 2
	\end{bmatrix}
\end{align*}

Thus, the matrix $D=\mbox{block~diag}(\frac{1}{\sum_{j\in \mathcal{N}_1} a_{1j}}, \frac{1}{\sum_{j\in \mathcal{N}_2} a_{2j}}, \cdots, \frac{1}{\sum_{j\in \mathcal{N}_N} a_{Nj}})$ is given by $D=\mbox{block~diag}(1,\frac{1}{2},\frac{1}{3},\frac{1}{2})$.

The eigenvalues of $H$ are $0.794, 1.000, 3.103\pm0.666i$, and the eigenvalues of $DH$ are $0.380, 1.000, 1.310\pm0.196i$. Let $\omega=0.5$ which satisfies $0<\omega \leq 2\times0.380$. 

\begin{figure}
	\centering
	\includegraphics[width=5.5cm]{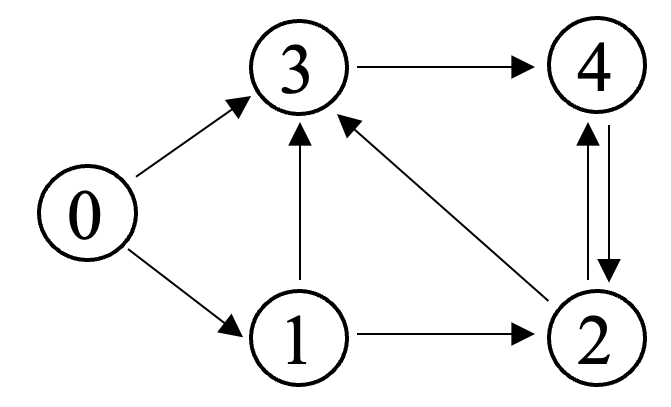}
	\caption{Communication digraph $\mathcal{G}$}
	\label{digraph}
\end{figure}

\subsection{Implementation of PI algorithm \ref{algpi}}
{\color{black}The initial conditions are randomly set as $v(0)=\mbox{col}(0.1, 0.3)$, $x_1(0)=\mbox{col}(1.1, 2.1)$, $x_2(0)=\mbox{col}(1.2, 2.2)$, $x_3(0)=\mbox{col}(1.3, 2.3)$, $x_4(0)=\mbox{col}(1.4, 2.4)$, $\zeta_i(0)=\mbox{col}(0, 0, 0, 0)$, $\hat{z}_i(0)=\mbox{col}(0, 0)$, $\forall i=1, \cdots, 4$. The simulation is performed with the initial input $u_i^0=K^{\rho_i}_{P0}\rho_i+\delta$ is injected to the system, where $K^{\rho_i}_{P0}=-\begin{bmatrix}
		10 & 2 & 120  & 60  & -2  & 1
	\end{bmatrix}$, $\delta=20(\sin(1t)+\sin(7t)+\sin(10t)+\sin(16t))$, for $i=1,2,3,4$. We wait for $3\sec$ for the convergence of the $e_{x_i}$. Then, let $t_j=3+0.1j$, $j=0,1,\cdots,s$ and $s=50$, the data is collected from $3\sec$ to $8\sec$ in order to guarantee \eqref{rankconpiz}.
	
	For implementing  Algorithm \ref{algpi}, we let $\varepsilon=0.001$. Then, it takes about 10 iterations for the convergence criterion $||P^{\rho_i}_{Pk}-P^{\rho_i}_{P(k-1)}||<\varepsilon$ to be satisfied. The comparison of the $P_{Pk}^{\rho_{i}}$ and $-B_\rho^TP_{Pk}^{\rho_{i}}$ with the actual values $\bar{P}^*_\rho$ and $-B_\rho^T\bar{P}^*_\rho$ are shown in Fig. \ref{PPI} and Fig. \ref{KPI}, respectively.
	\begin{figure}
		\centering
		\subfigtopskip=2pt
		\subfigbottomskip=2pt
		\subfigcapskip=-5pt
		\hspace{-0.5cm}
		\subfigure[agent $1$]{
			\includegraphics[width=0.48\linewidth]{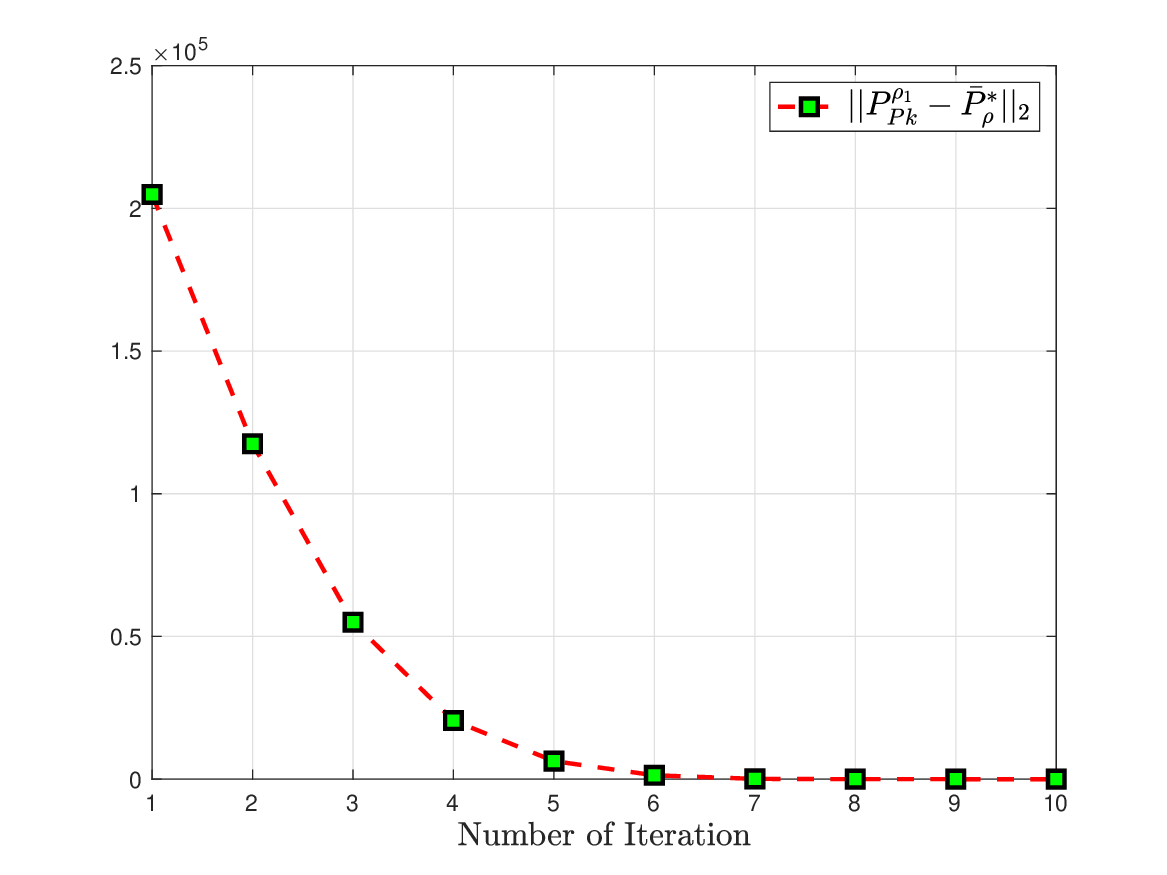}}
		\quad
		\hspace{-0.8cm}
		\subfigure[agent $2$]{
			\includegraphics[width=0.48\linewidth]{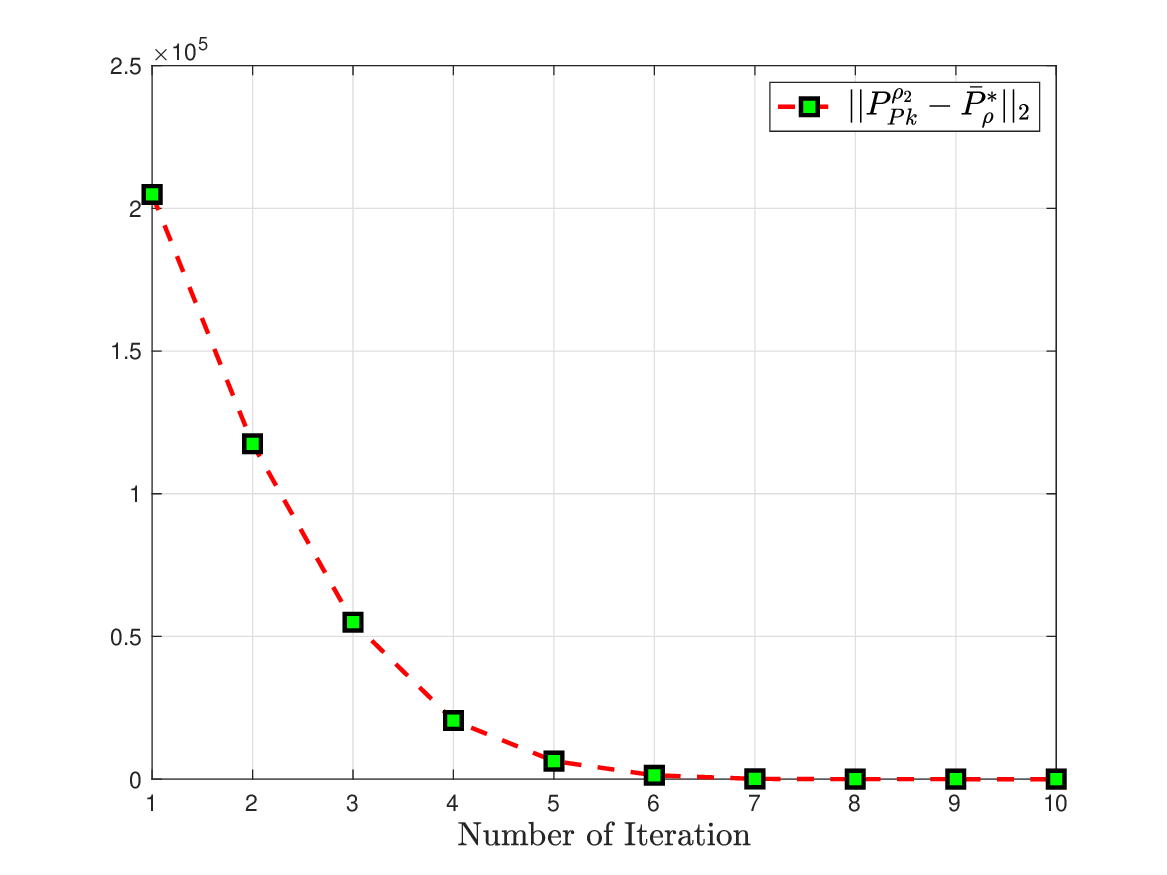}}
		
		\hspace{-0.5cm}
		\subfigure[agent $3$]{
			\includegraphics[width=0.48\linewidth]{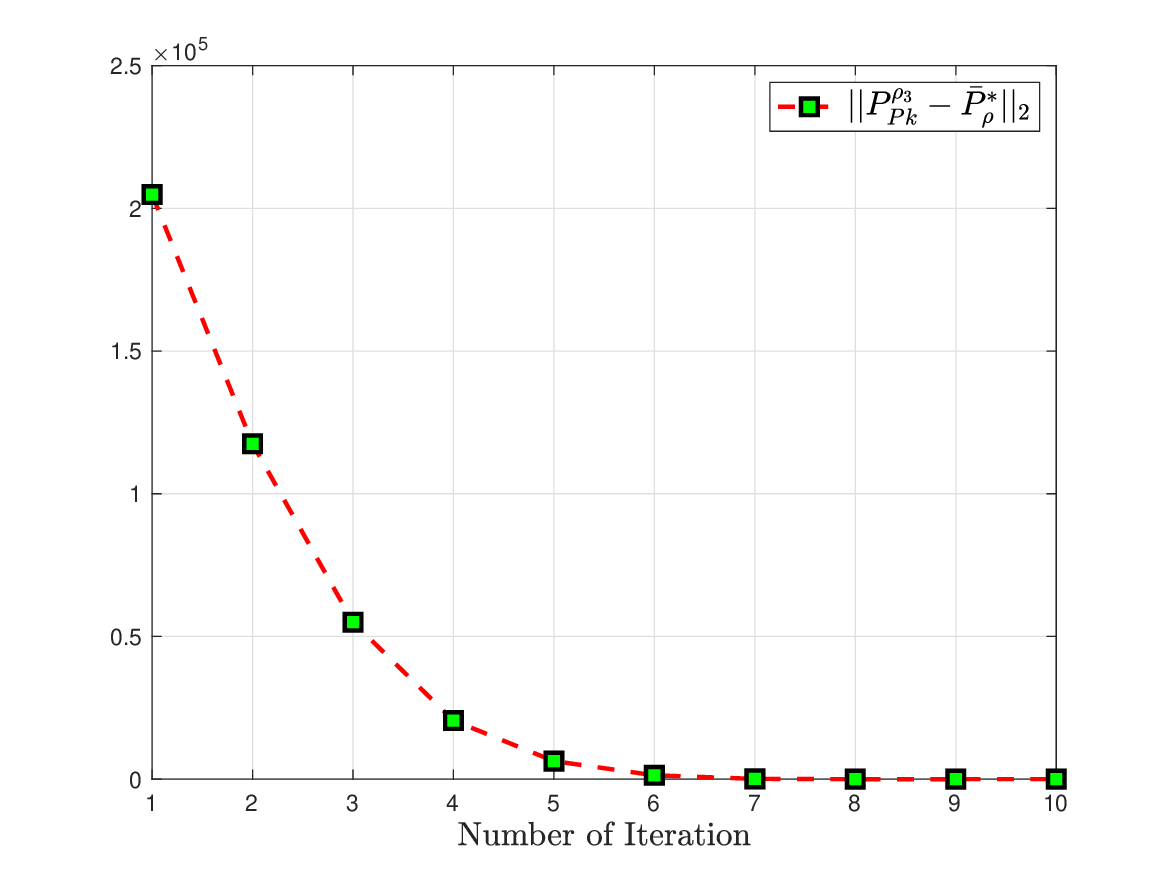}}
		\quad
		\hspace{-0.8cm}
		\subfigure[agent $4$]{
			\includegraphics[width=0.48\linewidth]{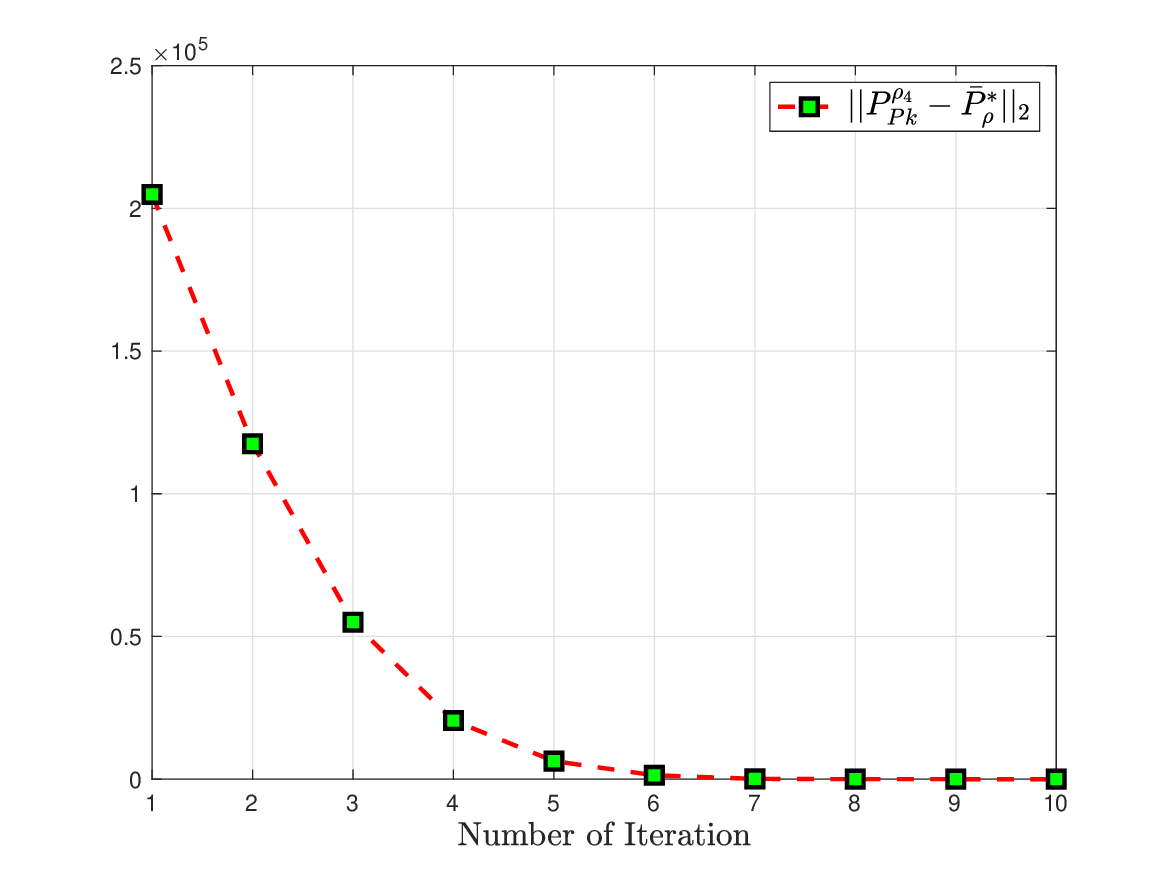}}
		
		\caption{Comparison of $P_{Pk}^{\rho_{i}}$ and the actual value $\bar{P}^*_\rho$}
		\label{PPI}
	\end{figure}
	
	\begin{figure}
		\centering
		\subfigtopskip=2pt
		\subfigbottomskip=2pt
		\subfigcapskip=-5pt
		\hspace{-0.5cm}
		\subfigure[agent $1$]{
			\includegraphics[width=0.48\linewidth]{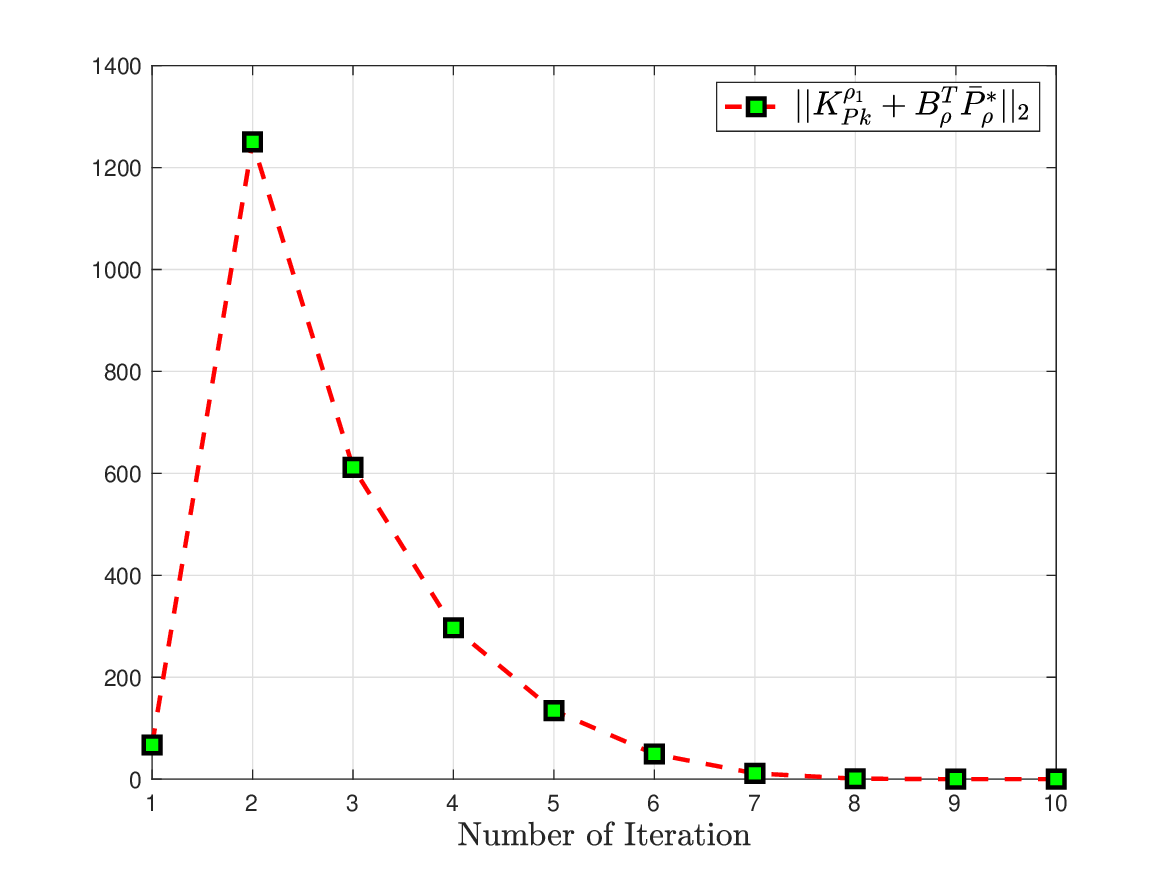}}
		\quad
		\hspace{-0.8cm}
		\subfigure[agent $2$]{
			\includegraphics[width=0.48\linewidth]{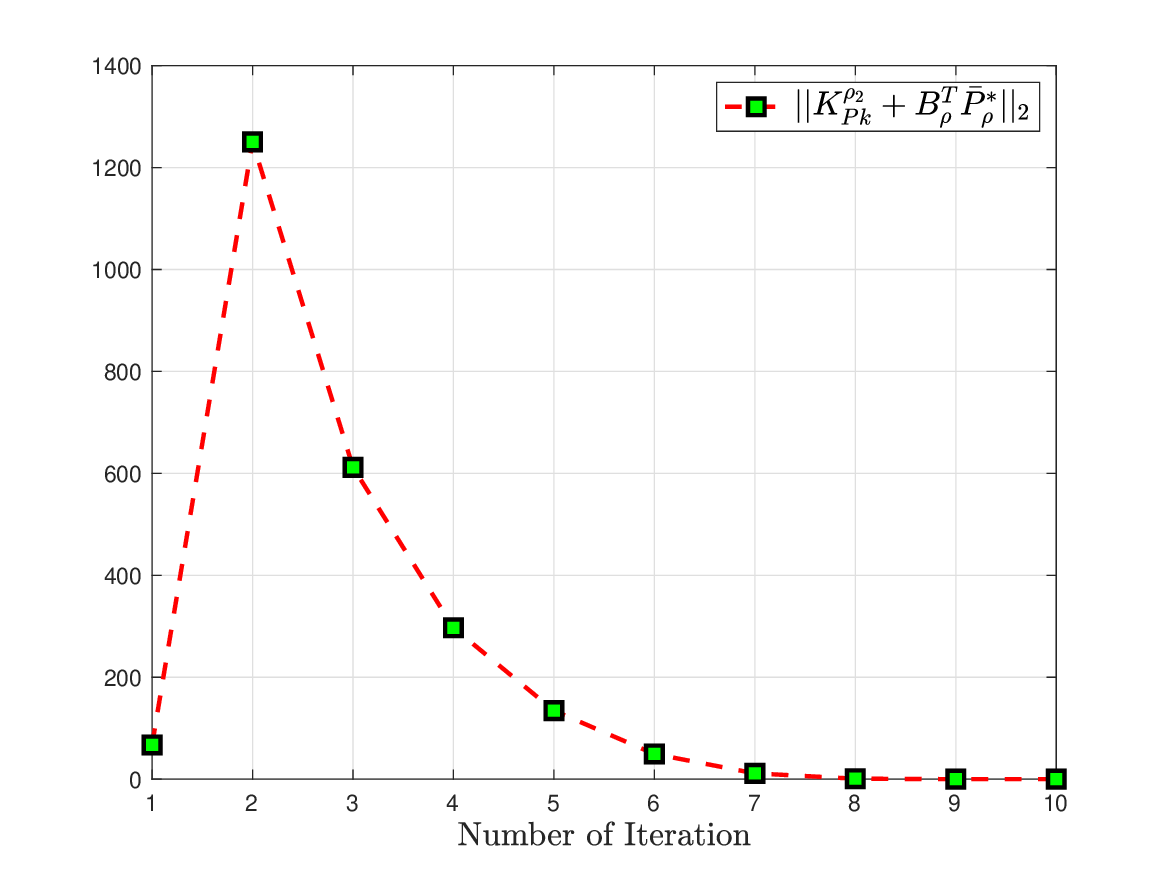}}
		
		\hspace{-0.5cm}
		\subfigure[agent $3$]{
			\includegraphics[width=0.48\linewidth]{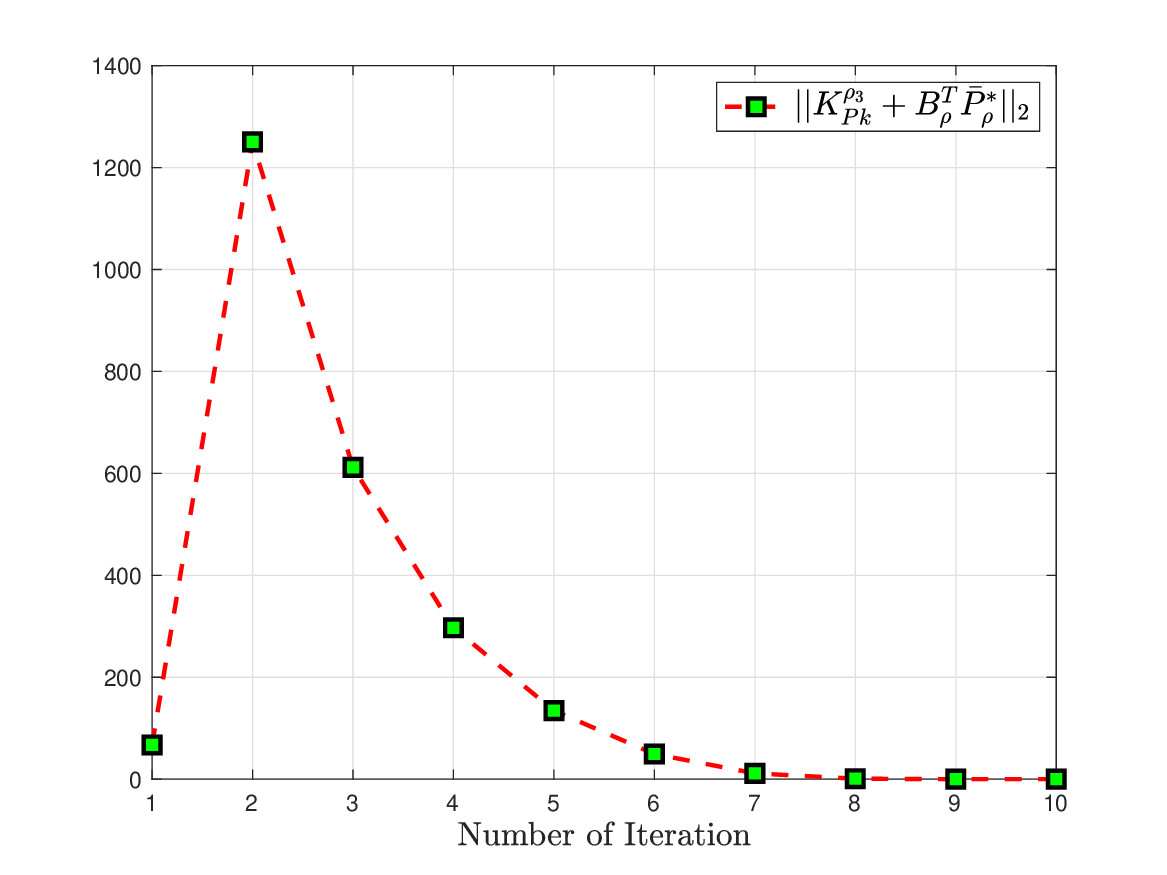}}
		\quad
		\hspace{-0.8cm}
		\subfigure[agent $4$]{
			\includegraphics[width=0.48\linewidth]{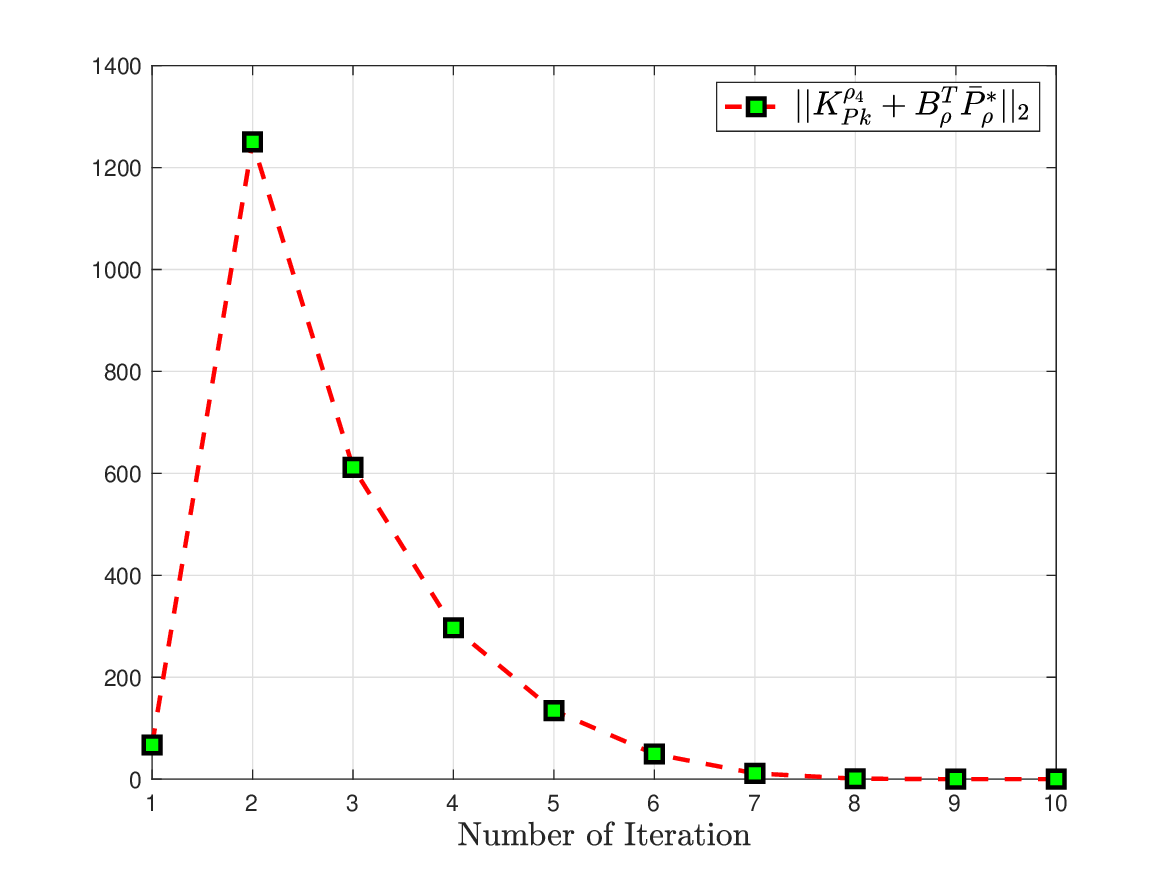}}
		
		\caption{Comparison of $K_{Pk}^{\rho_{i}}$ and the actual value $-B_\rho \bar{P}^*_\rho$}
		\label{KPI}
	\end{figure}

	Control law \eqref{controller2} starts to operate at $t=8\sec$. Fig. \ref{ePI} shows the error between the measurement output $y_i$ and the reference signal $y_0$ after applying the control law. As expected, the controller works satisfactorily. 
	\begin{figure}
		\centering
		\includegraphics[width=0.95\linewidth]{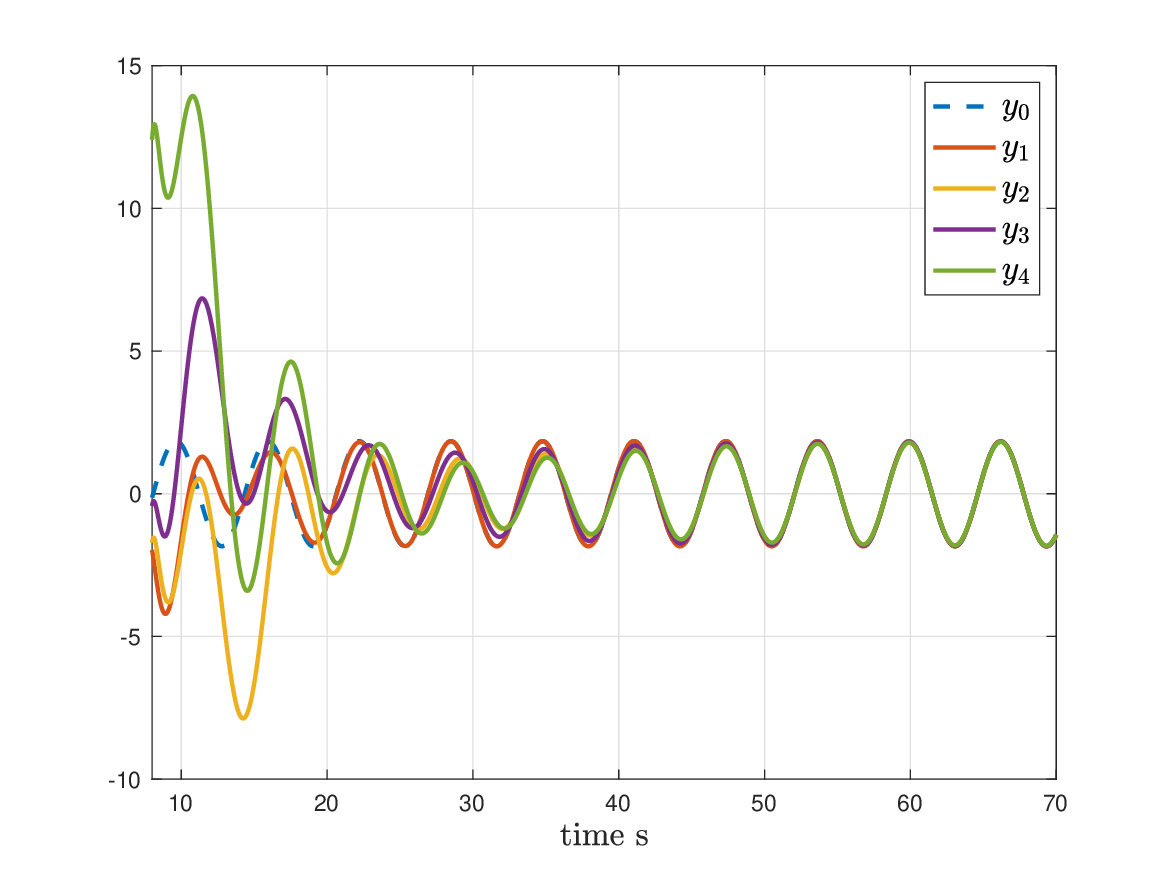}
		\caption{Plots of the system output $y_i$ and the reference signals $-Fv$ after control policy updated.}
		\label{ePI}
\end{figure}}

\subsection{Implementation of VI algorithm \ref{vialg2}}
The initial conditions are randomly set as $v(0)=\mbox{col}(0.1, 0.3)$, $x_1(0)=\mbox{col}(1.1, 2.1)$, $x_2(0)=\mbox{col}(1.2, 2.2)$, $x_3(0)=\mbox{col}(1.3, 2.3)$, $x_4(0)=\mbox{col}(1.4, 2.4)$, $\zeta_i(0)=\mbox{col}(0, 0, 0, 0)$, $\hat{z}_i(0)=\mbox{col}(0, 0)$, $\forall i=1, \cdots, 4$. The simulation is performed with the exploration initial input $u_i^0=\delta_i$ is injected to the system, where 
\begin{equation} \nonumber
	\begin{aligned}
		\delta_1=&20(\sin(1t)+\sin(7t)+\sin(10t)+\sin(16t))\\
		\delta_2=&20(\sin(4t)+\sin(7t)+\sin(10t)+\sin(16t))\\
		\delta_3=&20(\sin(4t)+\sin(7t)+\sin(10t)+\sin(16t))\\
		\delta_4=&20(\sin(1t)+\sin(4t)+\sin(7t)+\sin(10t)+\sin(16t))\\
	\end{aligned}
\end{equation}
are {\color{black}the exploration noise}. We wait for $3\sec$ for the convergence of the $e_{x_i}$. Then, let $t_j=3+0.1j$, $j=0,1,\cdots,s$ and $s=50$, the data is collected from $3\sec$ to $8\sec$ in order to guarantee \eqref{rank2}. 

For implementing  Algorithm \ref{vialg2}, the related parameters are set as $P_{V0}^{\rho_i}=I_6$, $B_{\rho}=\mbox{col} (0, 1, 0, 0, 0, 0)$, $B_j=\{P \in \mathcal{P}^6: \|P\|\leq 500(j+1)\}$, $\epsilon_k=10/(0.25k+1000)$, $\varepsilon=0.01$. Then, it takes about 3350 iterations for the convergence criterion $||\tilde{P}_{V(k+1)}^{\rho_{i}}-P_{Vk}^{\rho_{i}}||/\epsilon_k<\varepsilon$ to be satisfied. The comparison of the $P_{Vk}^{\rho_{i}}$ and $-B_\rho^TP_{Vk}^{\rho_{i}}$ with the actual values $\bar{P}^*_\rho$ and $-B_\rho^T\bar{P}^*_\rho$ are shown in Fig. \ref{PVI} and Fig. \ref{KVI}, respectively.
\begin{figure}
	\centering
	\subfigtopskip=2pt
	\subfigbottomskip=2pt
	\subfigcapskip=-5pt
	\hspace{-0.5cm}
	\subfigure[agent $1$]{
		\label{eg1sub.1}
		\includegraphics[width=0.48\linewidth]{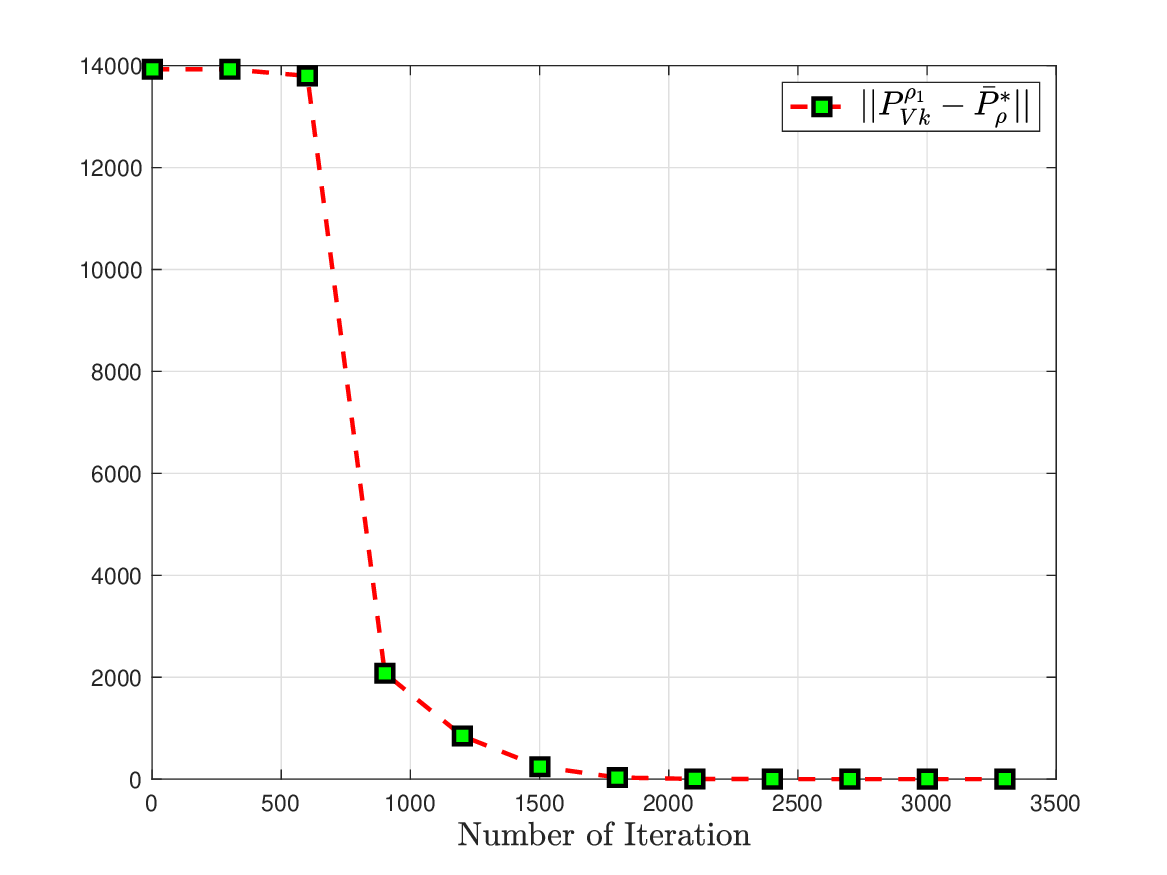}}
	\quad
	\hspace{-0.8cm}
	\subfigure[agent $2$]{
		\label{eg1sub.2}
		\includegraphics[width=0.48\linewidth]{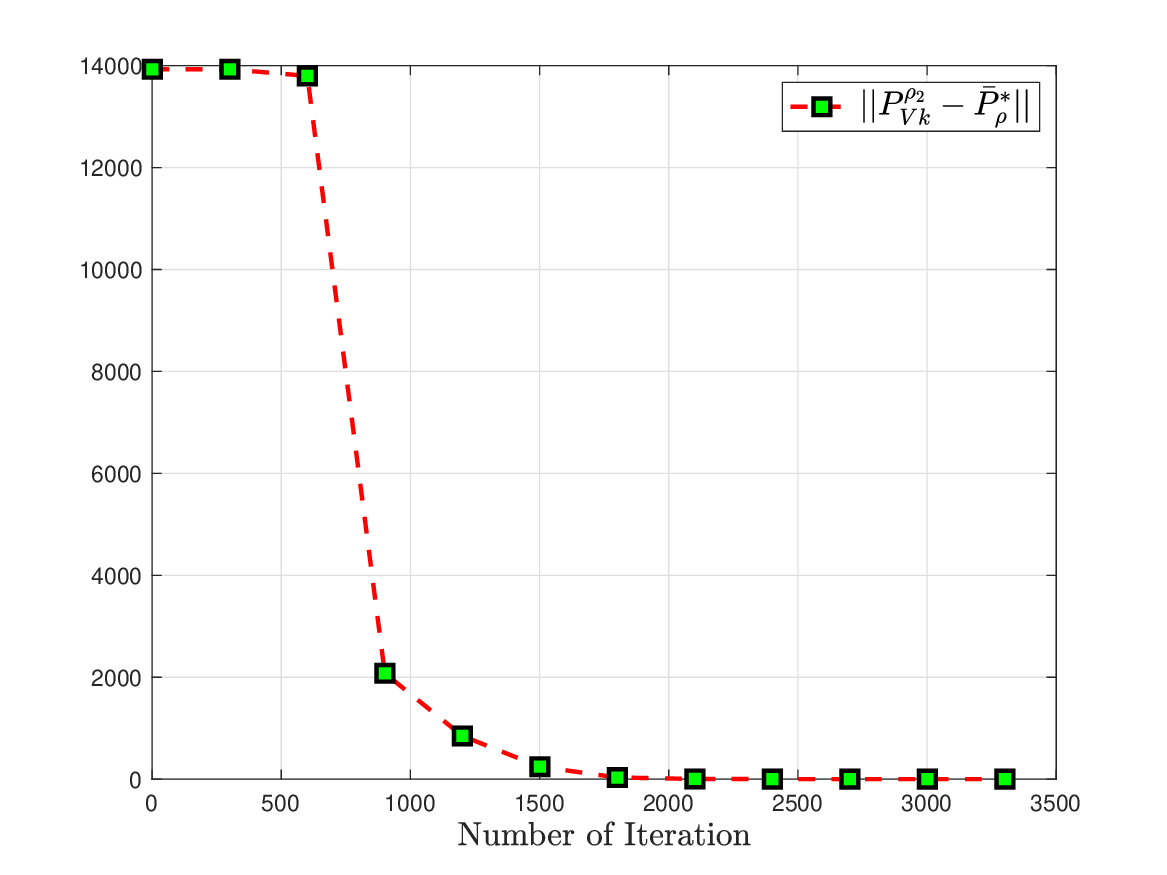}}
	
	\hspace{-0.5cm}
	\subfigure[agent $3$]{
		\label{eg1sub.3}
		\includegraphics[width=0.48\linewidth]{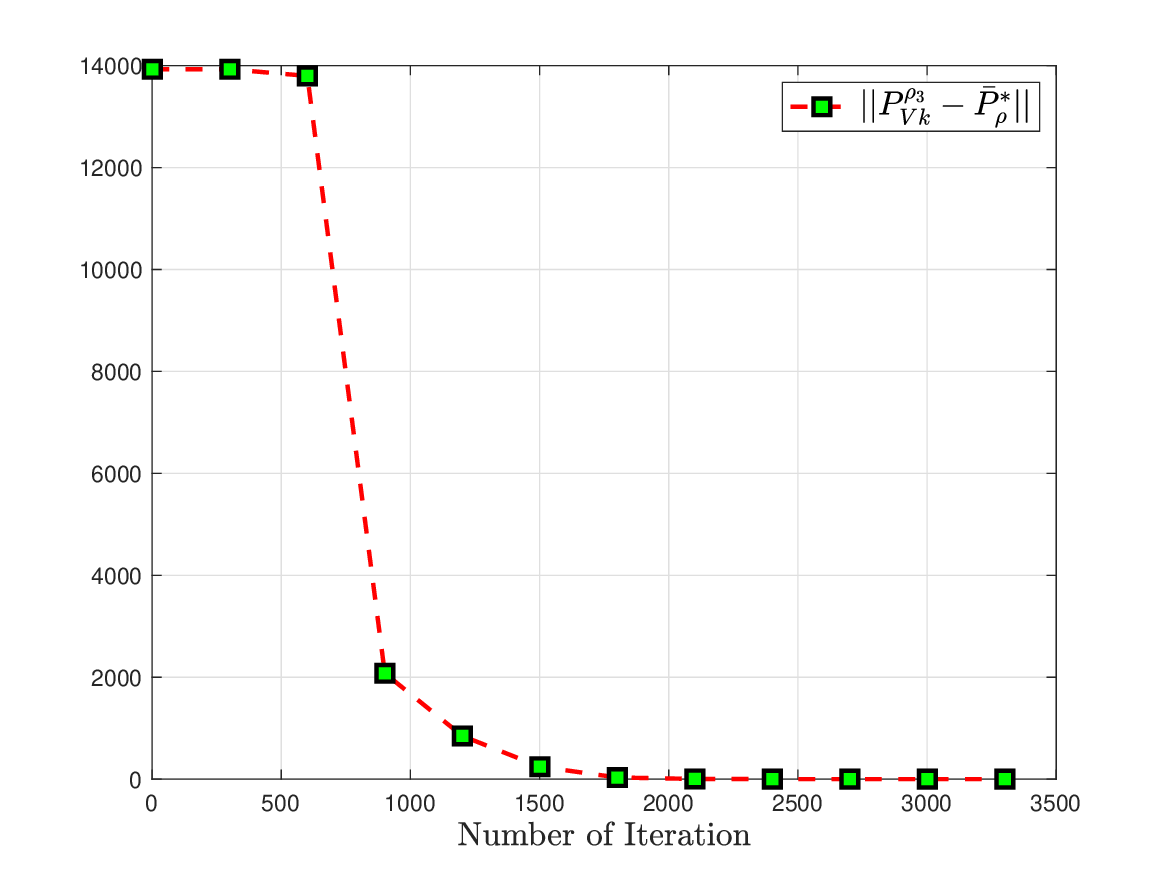}}
	\quad
	\hspace{-0.8cm}
	\subfigure[agent $4$]{
		\label{eg1sub.4}
		\includegraphics[width=0.48\linewidth]{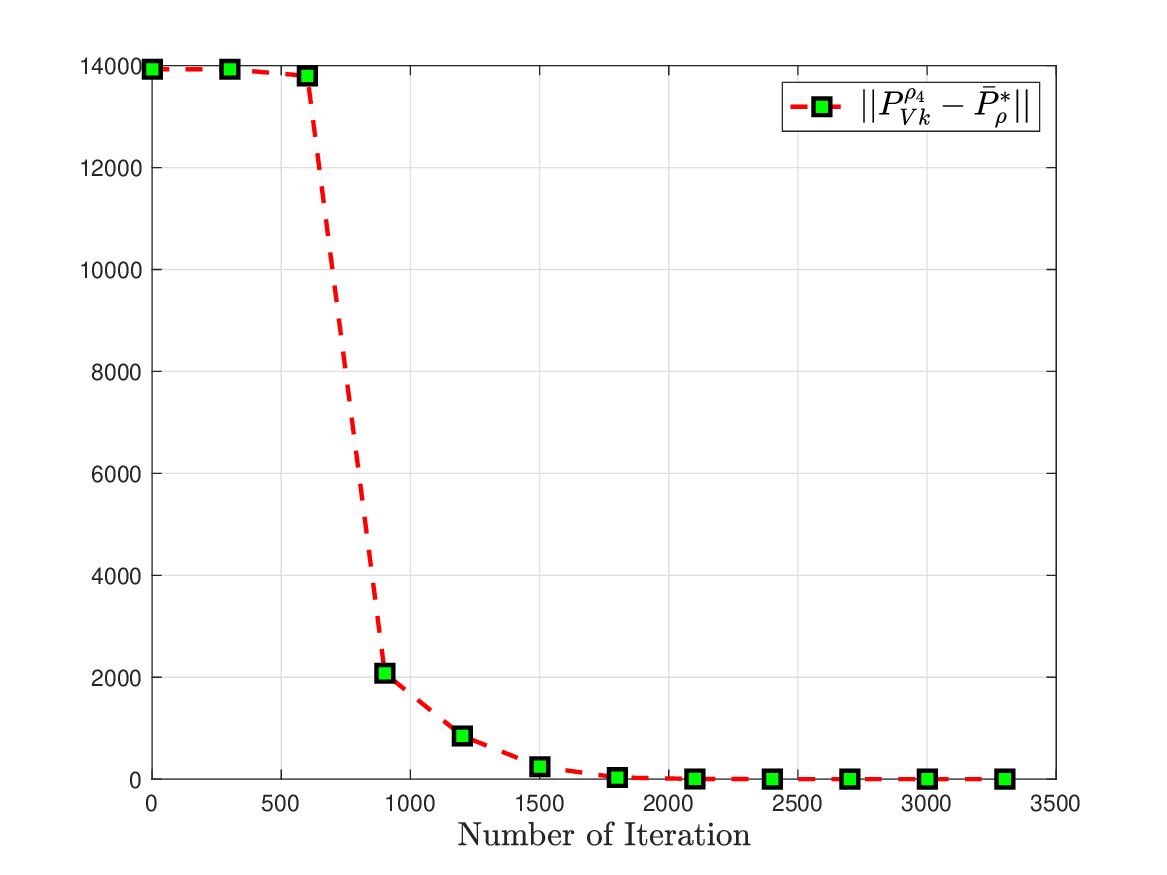}}
	
	\caption{Comparison of $P_{Vk}^{\rho_{i}}$ and the actual value $\bar{P}^*_\rho$}
	\label{PVI}
\end{figure}

\begin{figure}
	\centering
	\subfigtopskip=2pt
	\subfigbottomskip=2pt
	\subfigcapskip=-5pt
	\hspace{-0.5cm}
	\subfigure[agent $1$]{
		\includegraphics[width=0.48\linewidth]{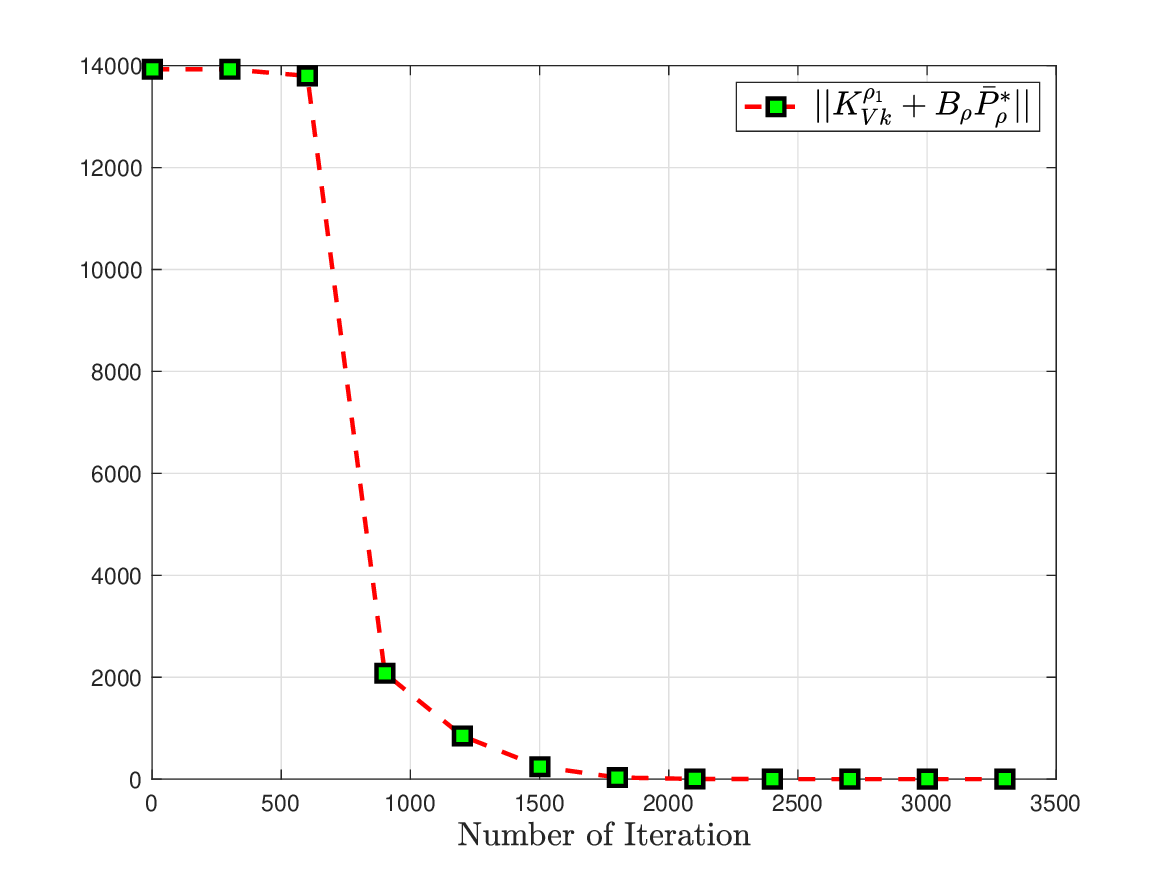}}
	\quad
	\hspace{-0.8cm}
	\subfigure[agent $2$]{
		\includegraphics[width=0.48\linewidth]{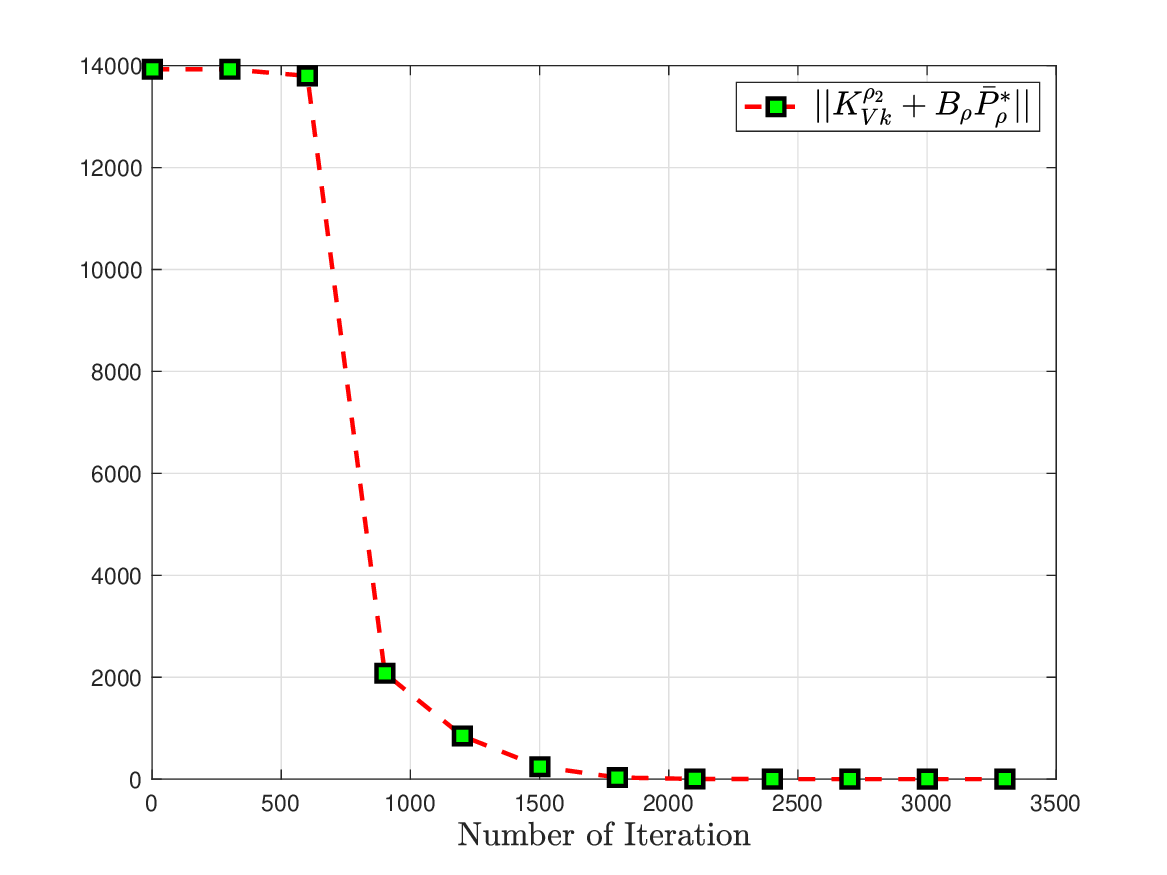}}
	
	\hspace{-0.5cm}
	\subfigure[agent $3$]{
		\includegraphics[width=0.48\linewidth]{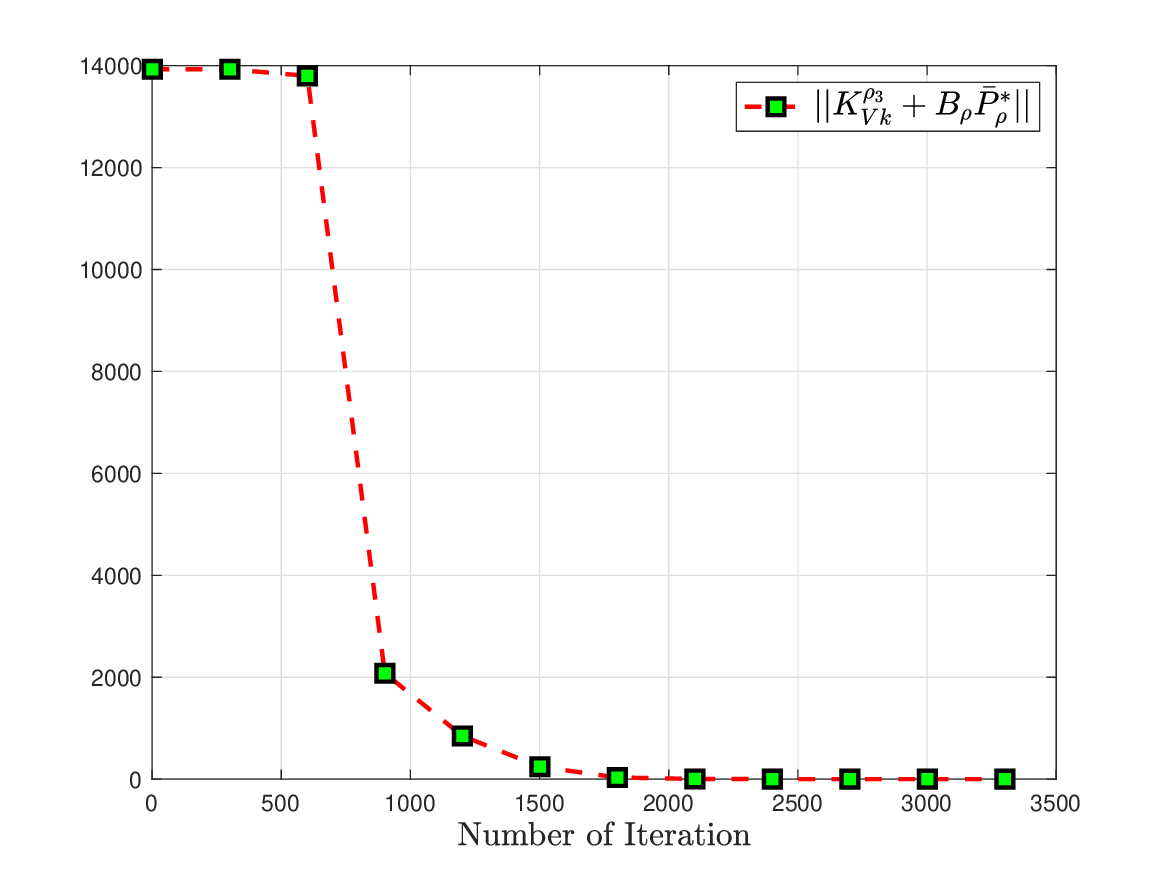}}
	\quad
	\hspace{-0.8cm}
	\subfigure[agent $4$]{
		\includegraphics[width=0.48\linewidth]{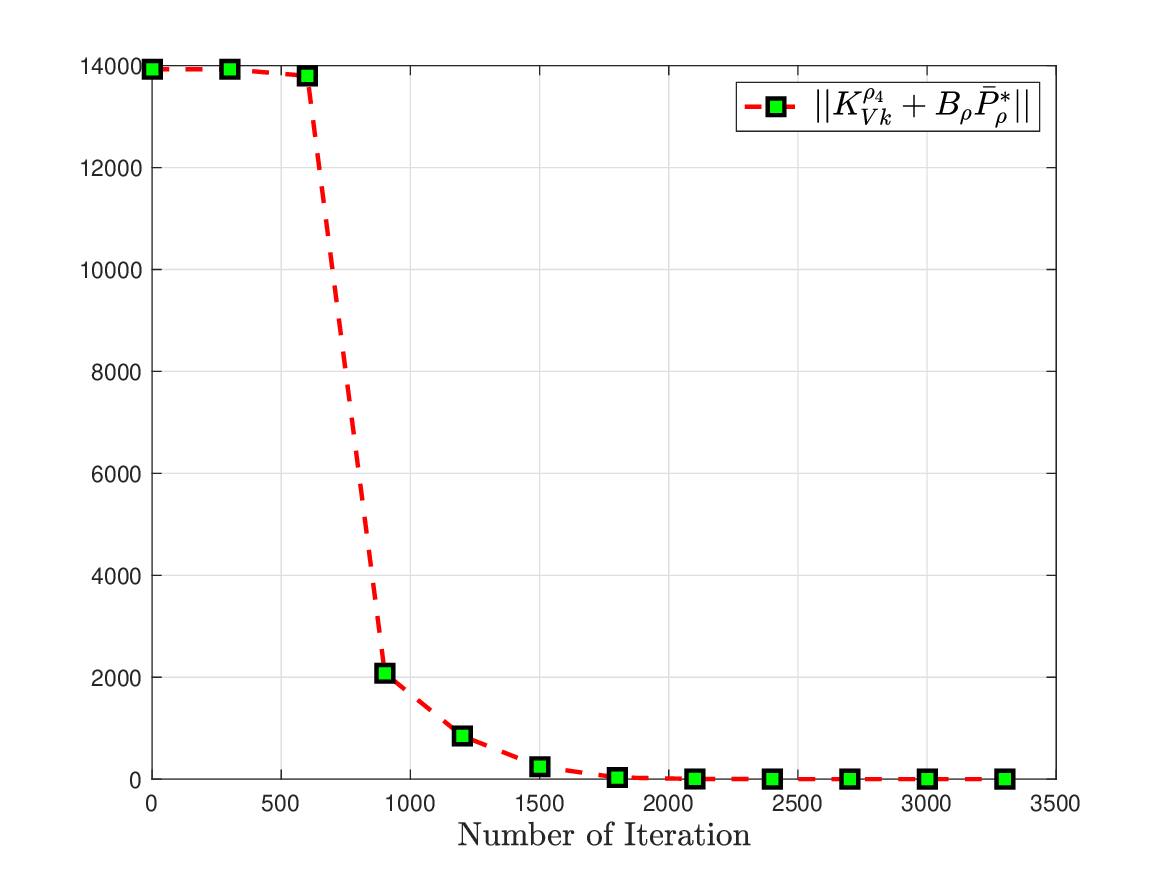}}
	
	\caption{Comparison of $K_{Vk}^{\rho_{i}}$ and the actual value $-B_\rho \bar{P}^*_\rho$}
	\label{KVI}
\end{figure}

%
%
Control law \eqref{controller2} starts to operate at $t=8\sec$. Fig. \ref{eytil} shows error between the measurement output $y_i$ and the reference signal $y_0$ after applying the control law. As expected, the controller works satisfactorily. 
\begin{figure}
\centering
\includegraphics[width=0.95\linewidth]{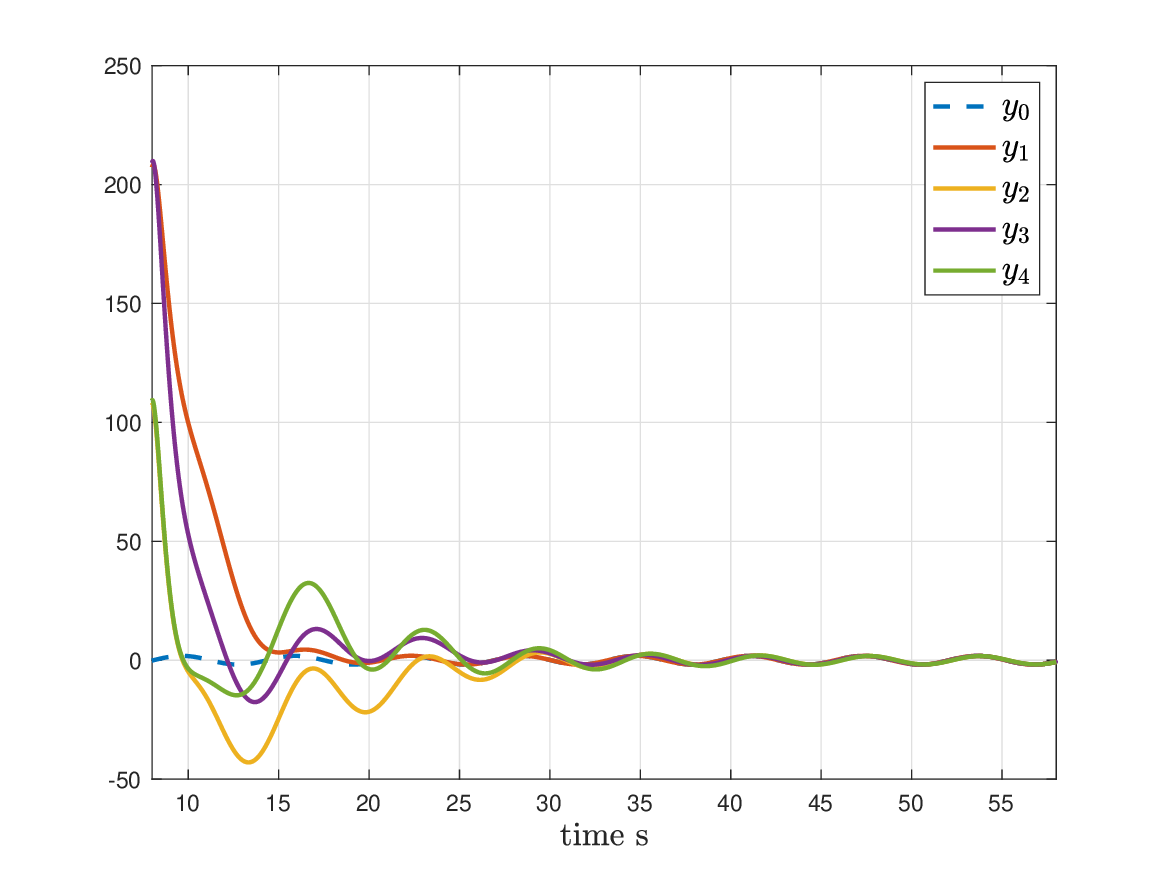}
\caption{Plots of the system output $y_i$ and the reference signals $-Fv$ after control policy updated.}
\label{eytil}
\end{figure}

\section{Conclusions}\label{conclusion}
In this paper, by utilizing the distributed internal model, we have studied the output-based cooperative output regulation problem for unknown linear systems using both the PI- and VI-based data-driven approaches. We have first defined an augmented system based on {\color{black}an observer} without explicitly relying on the observer gain and shown that the output-based cooperative output regulation problem for the given plant can be converted into the  state-based cooperative output regulation problem for the auxiliary systems. Then, we have further implemented our output feedback control law by both the PI- and VI-based data-driven approaches
so that it applies to  unknown linear systems. By taking advantage of the known  input matrix of the auxiliary system,  
our result significantly weakens the solvability condition and reduces the computational cost.  The system considered in this paper is homogeneous. A natural future work is to consider the CORP for heterogeneous multi-agent systems. 
\ifCLASSOPTIONcaptionsoff
\newpage
\fi

\end{document}